\documentclass[pdflatex, sn-mathphys-num]{sn-jnl}

\usepackage{graphicx}%
\usepackage{multirow}%
\usepackage{amsmath,amssymb,amsfonts}%
\usepackage{amsthm}%
\usepackage{mathrsfs}%
\usepackage[title]{appendix}%
\usepackage{xcolor}%
\usepackage{textcomp}%
\usepackage{manyfoot}%
\usepackage{booktabs}%
\usepackage{algorithm}%
\usepackage{algorithmicx}%
\usepackage{algpseudocode}%
\usepackage{listings}%
\usepackage{verbatim}%

\theoremstyle{thmstyleone}%
\newtheorem{theorem}{Theorem}
\newtheorem{proposition}[theorem]{Proposition}%

\newtheorem{corollary}[theorem]{Corollary}
\newtheorem{lemma}[theorem]{Lemma}

\theoremstyle{thmstyletwo}%

\theoremstyle{thmstylethree}%
\newtheorem{definition}[theorem]{Definition}%
\newtheorem{example}[theorem]{Example}%
\newtheorem{remark}[theorem]{Remark}%

\def\boldb{ \boldsymbol{b}}
\def\bc{ \boldsymbol{c}}

\def\bh{ \boldsymbol{h}}

\def\bw{ \boldsymbol{w}}
\def\bdel{ \boldsymbol{\delta}}
\newcommand{\ip}[2]{{\langle #1,#2\rangle}}

\newcommand{\C}{\mathbb C}
\newcommand{\R}{\mathbb R}
\newcommand{\N}{\mathbb{N}}
\newcommand{\Z}{\mathbb{Z}}
\newcommand{\Q}{\mathbb Q}

\newcommand{\dist}{{\rm dist}}

\newcommand{\PW}{\operatorname{PW}} 
\newcommand{\diag}{\operatorname{diag}} 

\usepackage[normalem]{ulem}

\begin{document}

\title{Unions of multiple exponential Riesz bases}


\author[1]{\fnm{Dae Gwan} \sur{Lee}}\email{daegwan@pknu.ac.kr, daegwans@gmail.com}

\author*[2]{\fnm{David} \sur{Walnut}}\email{dwalnut@gmu.edu}

\affil[1]{\orgdiv{Department of Applied Mathematics}, \orgname{Pukyong National University}, \orgaddress{\street{Yongso-ro~45, Nam-Gu}, \city{Busan}, \postcode{48513}, \country{Republic of Korea (South Korea)}}}

\affil*[2]{\orgdiv{Department of Mathematical Sciences}, \orgname{George Mason University}, \orgaddress{\street{4400~University Drive}, \city{Fairfax}, \state{VA} \postcode{22030}, \country{USA}}}

%


\abstract{
Let $c>0$, and let $S_1,\ldots,S_N\subset S_0\subset[0,c]$ be positive measure sets, with prescribed Riesz spectra $\Lambda_n\subset c^{-1}\Z$, $n = 0, 1, \ldots, N$. 
We give sufficient conditions on spectral shift parameters $\delta_n\in (0,1)$, and domain translation parameters $p_n\in\Z\setminus\{0\}$, under which,
with $\delta_0=p_0=0$, 
unions of the shifted spectra are Riesz spectra for the corresponding unions of translated domains,
that is, under which $\cup_{n\in J} (\Lambda_n + \delta_n c^{-1})$
is a Riesz spectrum for $\cup_{n\in J} (S_n + p_n c)$ for each $J\subseteq\{0,\,1,\,\dots,\,N\}$ containing $0$.  
With the domain $S_0$ the \emph{root} domain and $S_1,\,\dots,\,S_N$ the \emph{satellites}, we call $\cup_{n\in J} (S_n + p_n c)$ a \emph{rooted subunion}.  
The parameters are explicit and independent of the component domains, and the sufficient condition is that a \emph{coupling matrix}, which depends only on the parameters, is triangular and invertible.
For equal satellite domains, principal submatrices of the coupling matrix characterize rooted compatibility. 
When all component domains coincide, phase matrices characterize every subunion and give singular-value Riesz bounds. 
In this case, almost every choice of shifts gives a full hierarchy for arbitrary distinct integer translations. 
Prime Fourier matrices also give explicit shifts. The rooted construction extends to domains in a fundamental cell $C[0,1]^d$ 
with spectra in the dual lattice $C^{-T}\Z^d$.}





\maketitle


\section {Introduction}
\label{sec:intro}

For a discrete set $\Lambda \subset \R$ and a finite measure set $S \subset \R$, we write $E(\Lambda):=\{ e^{2 \pi  i \lambda (\cdot)} : \lambda \in \Lambda \}$ for the corresponding system of complex exponentials in $L^2(S)$, and we call $\Lambda$ its frequency spectrum and $S$ its spatial domain. 
When $E(\Lambda)$ forms a Riesz basis for $L^2(S)$, 
we call $\Lambda$ a Riesz spectrum for $S$ and $(\Lambda,S)$ a Riesz spectral pair; we also say that $\Lambda$ is Riesz spectral for $S$.

A simple yet fundamental and far-reaching fact is that the set $E(\Z)$ consisting of complex exponentials with integer frequencies forms an orthogonal basis for $L^2[0,1]$, also known as the Fourier basis.
This fact lies at the heart of Fourier analysis, enabling the representation of functions as series expansions.
However, in applications, frames and Riesz bases are often more flexible than orthogonal bases while retaining stable reconstruction and robustness to perturbations.
Therefore, exponential frames and exponential Riesz bases have been studied extensively over the past decades
\cite{CC18,CL22,DL19,GL14,Ko15,KN15,KNO21,Le22-unions,LPW23,LPW24-CubeTilings,LPW24-Parallelepipeds,Le12,LR00,LS01,PRW21,Se95,Yo01}.

Seip \cite{Se95} showed that for every interval $S\subset[0,1)$, there exists a set $\Lambda\subset\Z$ such that $E(\Lambda)$ is a Riesz basis for $L^2(S)$. He also established the existence of exponential Riesz bases for every union of two intervals, and for unions of three or more disjoint intervals under additional restrictions on the gaps between them.
Lyubarskii and Seip \cite{LS97} 
proved the existence for finite unions of disjoint intervals of equal length. 
Lev \cite{Le12} extended this result to finite unions whose interval lengths belong to $\alpha\Z+\beta\Z$ for some $\alpha,\beta>0$.  
Kozma and Nitzan \cite{KN15} proved that every finite union of disjoint intervals admits an exponential Riesz basis, that is, if $I_1, \ldots, I_N$ are disjoint intervals contained in $[0,1]$, then there exists a set $\Lambda \subset \Z$ such that $E(\Lambda)$ is a Riesz basis for $L^2 ( \cup_{n=1}^N \, I_n )$.
Since the Riesz basis property need not be preserved when sets are combined by taking unions (see, e.g., \cite{LS01}), Lee \cite{Le22-unions} gave sufficient conditions under which two exponential Riesz bases can be combined to obtain a basis for the union of their domains.

A stronger compatibility question asks whether spectra can be assigned to
individual domains, so that unions of the spectra yield Riesz bases for the corresponding unions of domains. 
Caragea and Lee \cite{CL22} showed that if $I_1, \ldots, I_N$, $I_\ell=[a_\ell,b_\ell]$, are disjoint subintervals of $[0,1]$ with the property that the numbers $1, a_1, \ldots, a_N, b_1, \ldots, b_N$ are linearly independent over $\Q$,
then there are pairwise disjoint subsets $\Lambda_1, \ldots, \Lambda_N$ of $\Z$ such that for every $J \subset \{ 1, \ldots , N \}$, the system $E( \cup_{n \in J} \, \Lambda_n )$ is a Riesz basis for $L^2 ( \cup_{n \in J} \, I_n )$.
Pfander, Revay and Walnut \cite{PRW21} proved that for any partition of $[0,1]$ into intervals $I_1, \ldots, I_N$, there exists a partition of $\Z$ into sets $\Lambda_1, \ldots, \Lambda_N$ such that the system $E( \cup_{n \in J} \, \Lambda_n )$ is a Riesz basis for $L^2 ( \cup_{n \in J} \, I_n )$ whenever $J \subset \{ 1, \ldots , N \}$ is a consecutive index set (see Theorems~1 and 2 in \cite{PRW21}).
Recently, Fu and Peng \cite{FP26} showed that 
if $I_1, I_2 \subset [0,1]$ are disjoint intervals with different lengths,
then there are disjoint sets $\Lambda_1, \Lambda_2 \subset \Z$ 
such that $E( \Lambda_n )$ is a Riesz basis for $L^2 ( I_n )$, $n =1, 2$, and $E( \Lambda_1 \cup \Lambda_2 )$ is a Riesz basis for $L^2 ( I_1 \cup I_2 )$.

We mention that not every domain admits an exponential Riesz basis. Kozma, Nitzan, and Olevskii \cite{KNO21} constructed a bounded set in $\R$ without one.
More recent nonexistence results cover balls in $\R^d$ for $d\geq2$ and nondegenerate triangles in $\R^2$ \cite{OC26}, as well as a class of planar sets containing disks and triangles \cite{Wan26}.

In this paper, we study simultaneous unions of prescribed exponential Riesz
bases using translations of their domains and shifts of their
lattice spectra. A triangular condition on a finite coupling
matrix gives the Riesz basis property for every subunion containing a distinguished root domain. 
We call such a subunion a \emph{rooted subunion}, and this the \emph{rooted subunion property}. 
The triangular conclusion can
also be obtained by iterating \cite[Theorem~1]{Le22-unions};
Remark~\ref{rem:iteration-Lee} explains the correspondence.
Our direct folding proof displays the full sampling operator
and its recursive inverse, and leads to matrix criteria for
equal satellite domains and to a higher-dimensional formulation.

The constructions discussed above start with a given domain and construct Riesz spectra for it.  
By contrast, the construction in this paper starts with given spectral pairs and finds spectral shifts
and domain translates that satisfy the rooted subunion property.
The shifted spectra generally lie in distinct cosets of the
original lattice, rather than in that lattice itself.
While relations among domains are understood up to Lebesgue null sets, relations among frequency sets are exact since all frequency components are discrete. 




\subsection*{Organization}

Section~\ref{sec:prelim} provides some preliminary facts on Hilbert space sequences and sampling theory. 
Section~\ref{sec:folding-sampling} introduces the folding and sampling operators, the
coupling matrix, and the interplay between them. 
Section~\ref{sec:triangular-coupling} contains the main results of this paper for rooted subunions of 
translated domains. 
The results are given in terms of triangularity of the coupling matrix, and provide hierarchical Riesz bases of exponentials for unions of 
translated domains.
This result is tied to \cite{Le22-unions}.  
This section also contains necessary conditions on the spectral shifts and domain translations,
together with some explicit constructions. 
In Section~\ref{sec:higher-dimensional}, the rooted subunion
property is shown to hold in higher dimensions.
Section~\ref{subsec:special-case} presents results when the satellite domains coincide (Section~\ref{sec:coincident_satellite})
and when both the satellite and root domains coincide (Section~\ref{sec:phase_matrix}).  
Necessary and sufficient conditions are given under which 
the rooted subunion property holds, and when the Riesz basis property holds for general subunions.
These conditions are given in terms
of the invertibility of every principal submatrix of the coupling matrix in the former case, and of the phase matrix in the latter.  
It is shown that these conditions hold for 
almost every choice of shifts and every choice of distinct integer translations (Section~\ref{sec:generic-invertibility}).
Section~\ref{sec:ComparisonRelatedWork}
compares our results with earlier work, and
Section~\ref{sec:conclusion} discusses further questions.


\section{Preliminaries}
\label{sec:prelim}



\begin{definition}[see e.g., \cite{Ch16,Yo01}]
\label{def:HilbertSpace-Sequences}
\rm
A sequence $\{ f_n \}_{n\in\Z}$ in a separable Hilbert space $\mathcal{H}$ is called
\begin{itemize}
\item[{\rm (1)}] a \emph{Bessel sequence} in $\mathcal{H}$ if there is a constant $\beta > 0$ (called the Bessel bound) such that
\[
\sum_{n\in\Z} |\langle f , f_n\rangle|^{2} 
\leq \beta \, \| f \|^2
\quad \text{for all} \;\; f \in \mathcal{H} ;
\]

\item[{\rm (2)}]  a \emph{frame} for $\mathcal{H}$ if there are constants $0 < \alpha \leq \beta < \infty$ (called the frame bounds) such that
\[
\alpha \, \| f \|^2 
\leq 
\sum_{n\in\Z} |\langle f , f_n\rangle|^{2} 
\leq \beta \, \| f \|^2
\quad \text{for all} \;\; f \in \mathcal{H} ;
\]

\item[{\rm (3)}]  a \emph{Riesz sequence} in $\mathcal{H}$ if there are constants $0 < \alpha \leq \beta < \infty$ (called the Riesz bounds) such that
\[
\alpha \, \| \bc \|_{\ell_2}^2
\leq \Big\| \sum_{n\in\Z} c_n \, f_n \Big\|^2
\leq \beta \, \| \bc \|_{\ell_2}^2
\quad \text{for all} \;\; \bc = \{c_n\}_{n\in\Z} \in \ell_2 (\mathbb Z) ;
\]

\item[{\rm (4)}]  a \emph{Riesz basis} for $\mathcal{H}$ if it is a complete Riesz sequence in $\mathcal{H}$.
\end{itemize}
\end{definition}


These sequences can be completely characterized in terms of the associated synthesis map. 
For a sequence $\{ f_n \}_{n\in\Z} \subset \mathcal{H}$, its \emph{synthesis map} is defined as 
\[
T : \ell_2(\Z) \to \mathcal{H};\qquad \{ c_n \}_{n\in\Z} \; \mapsto \; \sum_{n\in\Z} c_n f_n . 
\]
\begin{proposition}\label{prop:synth-map-equivalences}
$\{ f_n \}_{n\in\Z} \subset\mathcal{H}$ is 
\begin{itemize}
\item[{\rm (1)}] a Bessel sequence in $\mathcal{H}$ if and only if $T$ is a well-defined operator from $\ell_2 (\mathbb Z)$ into $\mathcal{H}$. 
In this case, the operator $T$ is bounded with $\| T \| \leq \sqrt{\beta}$ where $\beta$ is the associated Bessel bound \cite[Lemma~3.2.1, Theorem~3.2.3, Corollary~3.2.4]{Ch16}; 


\item[{\rm (2)}]  a frame for $\mathcal{H}$ if and only if $T$ is a surjective bounded operator from $\ell_2 (\mathbb Z)$ into $\mathcal{H}$ \cite[Theorem~5.5.1]{Ch16};

\item[{\rm (3)}]  a Riesz sequence in $\mathcal{H}$ if and only if $T$ is an injective bounded operator from $\ell_2 (\mathbb Z)$ into $\mathcal{H}$ with closed range\footnote{Indeed, the Riesz inequalities give a bounded extension of $T$ with $\|Tc\|\geq\sqrt{\alpha}\|c\|$. Conversely, a bounded injective operator with closed range has a bounded inverse on its range, giving the lower Riesz inequality, while boundedness gives the upper Riesz inequality.} \cite[Definition~3.7.1]{Ch16}; 


\item[{\rm (4)}]  a Riesz basis for $\mathcal{H}$ if and only if $T$ is a bounded isomorphism from $\ell_2 (\mathbb Z)$ onto $\mathcal{H}$ (cf.~\cite[Theorem~3.6.6, Theorem~5.5.1, Theorem~7.1.1]{Ch16}). 
\end{itemize}
Consequently, a sequence in $\mathcal{H}$ is a Riesz basis if and only if it is both a frame and a Riesz sequence (also see Lemma~1 in \cite{KN15}). 
\end{proposition}


\begin{definition}
\label{def:FourierTransform}
\rm
The \emph{Fourier transform} is defined by 
\[
\mathcal{F} [f] (\omega) = \widehat{f} (\omega) = \int_{-\infty}^{\infty} f(t) \, e^{- 2 \pi i t \omega} \, dt ,
\quad f \in L^1(\R) \cap L^2(\R) ,
\]
which extends to a unitary operator from
$L^{2}(\mathbb{R})$ onto $L^{2}(\mathbb{R})$.
\end{definition}

\begin{definition}
\label{def:PWspace}
The \emph{Paley--Wiener space} over a measurable set $S \subset \R$ is defined by 
\[
\PW(S) 
:= \;  \{ f \in L^2(\R) :    \widehat f=0 \;\; \text{almost everywhere on} \;\; \R \setminus S \}  \\
= \;  \mathcal{F}^{-1} \big[ L^2(S) \big]  , 
\]
equipped with the norm $\| f \|_{\PW(S)} := \| f \|_{L^2(\R)} = \| \widehat{f} \|_{L^2(S)}$. 
Here, $L^2(S)$ is identified with its zero extensions to $\R$. 
\end{definition}

If $S \subset \R$ has finite measure, then each $f \in \PW(S)$ has the continuous representative  
\begin{equation}\label{eqn:relation-between-PW-and-L2}
f(x) = \int_{S} \widehat{f} (\omega) \, e^{2 \pi i x \omega} \, d\omega
= \big\langle \widehat{f} , e^{- 2 \pi i x (\cdot)} \big\rangle_{L^2(S)} ,
\quad  x \in \R .
\end{equation}

\begin{definition}[see e.g., \cite{Yo01}]
\label{def:set-uniqueness-interpolation}
\rm
Let $S \subset \R$ be a finite measure set.
A discrete set $\Lambda \subset \R$ is called
\begin{itemize}
\item[{\rm (1)}]
\emph{a set of uniqueness} for $\PW(S)$ if the only function $f \in  \PW(S)$ satisfying $f(\lambda) = 0$ for all $\lambda \in \Lambda$ is the trivial function $f=0$;

\item[{\rm (2)}]
\emph{a set of sampling} for $\PW(S)$
if there are constants $0 < A \leq B < \infty$ such that
\[
A \, \| f \|_{\PW(S)}^2
\;\leq\;
\sum_{\lambda \in \Lambda} \big| f(\lambda) \big|^2
\;\leq\;
B \, \| f \|_{\PW(S)}^2
\quad \text{for all} \;\; f \in \PW(S) ;
\]

\item[{\rm (3)}]
\emph{a set of interpolation} for $\PW(S)$ if for each $\{ c_ \lambda \}_{\lambda \in \Lambda} \in \ell_2(\Lambda)$ there exists a function $f \in  \PW(S)$ with $f(\lambda) = c_\lambda$ for all $\lambda \in \Lambda$.
\end{itemize}
\end{definition}

For a discrete set $\Lambda \subset \R$, define 
the sampling operator
\begin{equation}\label{eqn:samp-operator}
R_\Lambda : \PW(S) \to \ell_2(\Lambda);\qquad f \; \mapsto \; \{ f(\lambda) \}_{\lambda\in\Lambda} . 
\end{equation}
Using \eqref{eqn:relation-between-PW-and-L2} and the fact that $E(-\Lambda) = \overline{E(\Lambda)}$, we obtain the following.

\begin{proposition}\label{prop:samp-equivalences}
Let $S\subset\R$ be a finite measure set, and let $\Lambda\subset\R$ be a discrete set.
\begin{itemize}
\item[(1)]
$E(\Lambda)$ is complete in $L^2(S)$ $\Leftrightarrow$ $\Lambda$ is a set of uniqueness for $\PW(S)$ $\Leftrightarrow$ $R_\Lambda$ is injective on $\PW(S)$. 


\item[(2)]
$E(\Lambda)$ is a frame for $L^2(S)$ $\Leftrightarrow$ $\Lambda$ is a set of sampling for $\PW(S)$ $\Leftrightarrow$ $R_\Lambda$ is an injective bounded operator from $\PW(S)$ into $\ell_2 (\Lambda)$ with closed range.

\item[(3)]
Assume that $E(\Lambda)$ is a Bessel sequence in $L^2(S)$.
Then $E(\Lambda)$ is a Riesz sequence in $L^2(S)$ $\Leftrightarrow$ $\Lambda$ is a set of interpolation for $\PW(S)$ $\Leftrightarrow$ $R_\Lambda$ is a surjective bounded operator from $\PW(S)$ into $\ell_2 (\Lambda)$.

\item[(4)]
Assume that $E(\Lambda)$ is a Bessel sequence in $L^2(S)$.
Then $E(\Lambda)$ is a Riesz basis for $L^2(S)$ if and only if $R_\Lambda$ is a bounded isomorphism from $\PW(S)$ onto $\ell_2 (\Lambda)$.
\end{itemize}
\end{proposition}
We point out that $E(\Lambda)$ is a Bessel sequence in $L^2(S)$ if $\Lambda \subset \R$ is separated and $S \subset \R$ is bounded (see \cite[p.\,135, Theorem~4]{Yo01}).
Therefore, all exponential systems considered in this paper are inherently Bessel sequences.


We will also use a direct Bessel inequality (cf.~\cite[p.\,82, Theorem~17]{Yo01}). 
If $S$ is contained in an interval of length $c$ and $\Lambda\subset c^{-1}\Z+\eta$, then Parseval's identity on that interval gives
\begin{equation}\label{eqn:lattice-bessel}
 \sum_{\lambda\in\Lambda}|f(\lambda)|^2\leq c\|f\|_2^2,
 \quad f\in\PW(S).
\end{equation}
This inequality follows by extending $\widehat f$ by zero and using the orthonormal basis $c^{-1/2}e^{-2\pi i(n/c+\eta)\omega}$ on the containing interval. 

\begin{lemma}[See e.g., Lemma~13 in \cite{LPW24-Parallelepipeds}]
\label{lem:RB-basic-operations}
Let $\Lambda \subset \R^d$ be a discrete set and $S \subset \R^d$ be a measurable set. If $E(\Lambda)$ is a Riesz basis for $L^2(S)$, then for any $a, b \in \R^d$, the system $E(\Lambda + a)$ is a Riesz basis for $L^2(S + b)$. 
\end{lemma}


\section{The Folding and Sampling Operators}
\label{sec:folding-sampling}

In this section, we introduce some useful operators based on the following observation.  
Let $S_0\subset [0,c]$, $c>0$, be the \emph{root domain}, let $S_1,\ldots,S_N\subseteq S_0$ be the \emph{satellite domains}, 
and let $\Omega$ be the union of $S_0$ and the translated satellite domains $S_n+p_nc$, i.e., $\Omega = S_0\cup \bigcup_{n=1}^N (S_n + p_n c)$. 
Consider the Riesz spectral pairs $(\Lambda_j,S_j)$ for $0\le j\le N$, with $\Lambda_j \subseteq c^{-1}\Z$.
Every function in $f\in\PW(\Omega)$ is written uniquely as a \emph{folded} combination $f = g+\sum_{k}(1-e^{2\pi i p_k c(\cdot)})h_k$ 
of functions $g\in\PW(S_0)$ and $h_k\in\PW(S_k)$ (Lemma~\ref{lem:folding-isomorphism}). 
Each multiplier $1-e^{2\pi i p_k c(\cdot)}$ vanishes on the root spectrum $\Lambda_0$, 
and on each shifted satellite spectrum $\Lambda_j + c^{-1}\delta_j$ it is constant and equal to a conjugated entry of the 
\emph{coupling matrix} \eqref{eqn:coupling-matrix}; hence sampling a folded function reduces to sampling its components, 
and the sampling operator of the union becomes a block operator matrix (see \eqref{eqn:block-matrix-rep}).

\begin{definition}\label{def:folding-map}
Let $c>0$, $N\in\N$, and for each $1\le n\le N$, let $S_n \subseteq S_0 \subseteq [0,c]$ be a positive measure set. 
Define
\begin{equation}\label{eqn:mathcalH}
 \mathcal H = \PW(S_0)\oplus\bigoplus_{n=1}^N\PW(S_n), 
\end{equation}
which is a Hilbert space with respect to the inner product
\[
\begin{split}
\ip{\bh^{(1)}}{\bh^{(2)}} 
&= \ip{(g^{(1)},\,h^{(1)}_1,\,\dots,\,h^{(1)}_N)}{(g^{(2)},\,h^{(2)}_1,\,\dots,\,h^{(2)}_N)} \\
&= \ip{g^{(1)}}{g^{(2)}}_{\PW(S_0)} + \sum_{n=1}^N \ip{h^{(1)}_n}{h^{(2)}_n}_{\PW(S_n)}. 
\end{split}
\]
For $1\le n\le N$, let $p_n \in \Z\setminus\{0\}$ be distinct and let $S_n' = S_n + p_n c$, so that 
$S_0,S_1',\ldots,S_N'$ are pairwise disjoint up to null sets. 
Let 
\[ 
\Omega = S_0\cup \bigcup_{n=1}^N S_n' = S_0\cup \bigcup_{n=1}^N (S_n + p_n c) , 
\]
and define the \emph{folding map} $\Phi\colon \mathcal{H} \to \PW(\Omega)$ by 
\begin{equation}\label{eqn:folding-map}
(g,h_1,\ldots,h_N) \mapsto
  g + \sum_{k=1}^N (1-e^{2\pi i p_k c (\cdot)}) h_k.
\end{equation}   
\end{definition}
The multiplication by $e^{2\pi i p_n c (\cdot)}$ shifts the support of $\widehat{h}_n$ 
from $S_n$ to $S_n' = S_n+p_nc$, 
so that $e^{2\pi i p_n c (\cdot)} h_n \in \PW (S_n')$,
while $g + h_1 + \ldots + h_N \in \PW(S_0)$ since $S_n \subset S_0$ for all $n$.

\begin{lemma}\label{lem:folding-isomorphism}
$\Phi$ is a bounded isomorphism from $\mathcal{H}$ onto $\PW(\Omega)$.
\end{lemma}
\begin{proof}
    It is clear that $\Phi$ is linear and by Plancherel's theorem is bounded.
Indeed, since the set $S_0$ and the translated supports $S_n+p_nc = S_n'$ of the
$\widehat{h_n}$ are pairwise disjoint up to null sets, we have that
    \begin{align*}
        \|\Phi(g,h_1,\,\dots,\,h_N)\|^2_{\PW(\Omega)}
        & = \bigg\|g + \sum_{n=1}^N (1-e^{2\pi i p_n c (\cdot)})h_n\bigg\|^2_{\PW(\Omega)} \\[0.4em]
        & = \bigg\|\bigg(g + \sum_{n=1}^N h_n\bigg) - \sum_{n=1}^N e^{2\pi i p_n c (\cdot)}h_n\bigg\|^2_{\PW(\Omega)} \\[0.4em]
        & = \bigg\|\bigg(\widehat{g} + \sum_{n=1}^N \widehat{h_n}\bigg) - \sum_{n=1}^N \widehat{h_n}(\cdot - p_n c)\bigg\|^2_{L^2(\Omega)} \\[0.4em]
        & = \bigg\|\widehat{g} + \sum_{n=1}^N \widehat{h_n}\bigg\|^2_{L^2(S_0)}
             + \sum_{n=1}^N \|\widehat{h_n}\|^2_{L^2(S_n)} \\[0.4em]
        & \le \bigg(\|\widehat{g}\|_{L^2(S_0)} + \sum_{n=1}^N \|\widehat{h_n}\|_{L^2(S_n)}\bigg)^2 + \sum_{n=1}^N \|\widehat{h_n}\|^2_{L^2(S_n)} \\[0.4em]
        & \le (N+1) \bigg(\|g\|^2_{\PW(S_0)} + \sum_{n=1}^N \|h_n\|^2_{\PW(S_n)}\bigg) + \sum_{n=1}^N \|h_n\|^2_{\PW(S_n)}\\[0.4em]
        & \le (N+2) \|(g,\,h_1,\,\dots,\,h_N)\|^2_{\mathcal{H}}.
    \end{align*}
Suppose that 
\[
\Phi(g,\,h_1,\,\dots,\,h_N) = g + \sum_{n=1}^N (1-e^{2\pi i p_n c (\cdot)})h_n \equiv 0.
\]
Since the sets $S_0,S_1',\ldots,S_N'$ are pairwise disjoint up to null sets, the functions $g+\sum_{n=1}^N h_n\in \PW(S_0)$ and $e^{2\pi i p_n c (\cdot)} h_n\in \PW(S_n')$ must be zero, so that $h_n\equiv 0$ for $1\le n\le N$, and $g\equiv 0$.  Therefore, $\Phi$ is injective.

To see that $\Phi$ is onto, let $f\in\PW(\Omega)$ and define $(g,h_1,\ldots,h_N)\in\mathcal{H}$ by
\begin{equation}\label{eqn:folding-inverse}
 \widehat g(\omega) = \widehat{f} (\omega) \, \chi_{S_0} (\omega) -\sum_{n=1}^N \widehat{h}_n (\omega) ,
 \quad
 \widehat{h}_n(\omega)=-\widehat{f}  (\omega+p_nc)  \, \chi_{S_n}(\omega).
\end{equation}
Then $\widehat g+\sum_{n=1}^N\widehat{h}_n=\widehat f\,\chi_{S_0}$ and $-\widehat{h}_n(\cdot-p_nc)=\widehat f\,\chi_{S_n'}$, so that $\Phi(g,h_1,\ldots,h_N)=f$ by the computation above.
Hence $\Phi$ is a bounded isomorphism.
\end{proof}

\begin{definition}\label{def:sampling-map}
Let $S_n$, $p_n$, $S_n'$, and $\Omega$ be as in Definition~\ref{def:folding-map}, and set $p_0=0$ and $S_0'=S_0$.
For $0\le n\le N$, let $\Lambda_n\subseteq c^{-1}\Z$. Let $\delta_0=0$, let $\delta_1,\ldots,\delta_N\in(0,1)$ be distinct, and let $\Lambda_n' = \Lambda_n + \delta_n c^{-1}$ for $0\le n\le N$. 
For $0\le n,\,k\le N$, define the \emph{sampling operators} 
\[
R_{n,k}\colon \PW(S_k) \longrightarrow \ell_2(\Lambda_n + \delta_n c^{-1}) = \ell_2(\Lambda_n'),\quad
f \mapsto \{f(\lambda)\}_{\lambda\in\Lambda_n'}.
\]
Define the operator
\begin{equation}\label{eqn:sampling-operator}
\widetilde{R} : \PW(\Omega) \longrightarrow  \ell_2(\Lambda_0) \oplus\bigoplus_{n=1}^N \ell_2(\Lambda_n') 
\; \simeq \ell_2 (\Lambda_0\cup\Lambda_1'\cup\cdots\cup\Lambda_N') 
\end{equation}
by
\[
f \mapsto \{f(\lambda)\}_{\lambda\in\Lambda_0}\,\oplus\,\{f(\lambda)\}_{\lambda\in\Lambda_1'}
                  \,\oplus\,\cdots\,\oplus\,\{f(\lambda)\}_{\lambda\in\Lambda_N'}.
\]
Define the \emph{coupling matrix}, $A$, by
\begin{equation}\label{eqn:coupling-matrix}
A = [A_{j,k}]_{j,k=1}^N = \big[1-e^{-2\pi i \delta_j p_k}\big]_{j,k=1}^N.
\end{equation}
\end{definition}

\begin{remark}\label{rem:block-matrix-rep}
\noindent (a).  The operators $R_{n,k}$ are bounded by the Bessel inequality \eqref{eqn:lattice-bessel}; 
indeed, we have $\| R_{n,k}h \|_{\ell_2(\Lambda_n')}^2 \leq c\|h\|_2^2$ for $h\in\PW(S_k)$, $0\leq n,\,k\leq N$,
since $S_k\subseteq [0,c]$ for all $k$.
The operator $\widetilde{R}$ is also bounded. Indeed, write $f\in \PW(\Omega)$ as
$f=\sum_{k=0}^N f_k$ with
$\widehat{f}_k=\widehat{f}\,\chi_{S_k'}$, where $S_0'=S_0$. 
Since each $S_k'$ lies in an interval of length $c$, we have $\sum_{\lambda\in\Lambda_n'}|f(\lambda)|^2 
\le \big(\sum_{k=0}^N\sqrt{c}\,\|f_k\|_2\big)^2 
\le (N+1)\,c\,\|f\|_{\PW(\Omega)}^2$ for $0\le n\le N$ by \eqref{eqn:lattice-bessel}, the triangle inequality, and the Cauchy--Schwarz inequality.
Consequently, we have 
\[
\|\widetilde{R} f\|^2_{\ell_2 (\Lambda_0\cup\Lambda_1'\cup\cdots\cup\Lambda_N')} \le (N+1)^2 c\, \|f\|^2_{\PW(\Omega)} ,
\quad f\in \PW(\Omega) .
\]

\smallskip\noindent (b). 
For the coupling matrix $A$ to be invertible, the shifts $\delta_n$ must be distinct (otherwise $A$ has identical rows) and the integers $p_n$ must be distinct (otherwise $A$ has identical columns). In this case, the sets $\Lambda_n'$ lie in distinct lattice cosets, and the translated domains $S_n'$ are pairwise disjoint up to null sets. 
Note that $\delta_n$ and $p_n$ are independent of the sets $\Lambda_n$ and $S_n$. 
\end{remark}



We now compute the samples of a folded function $\Phi(g,h_1,\ldots,h_N)$ on the root spectrum $\Lambda_0$ and on the shifted satellite spectra $\Lambda_n'$, $1\le n\le N$. Since $1-e^{2\pi ip_kc\lambda}$ vanishes for
$\lambda\in c^{-1}\Z$, and equals $\overline{A_{n,k}}$ for $\lambda\in\Lambda_n'$,
if $\lambda\in\Lambda_0$ then
\[
\Phi(g,\,h_1,\,\dots,\,h_N)(\lambda) = g(\lambda) + \sum_{k=1}^N (1-e^{2\pi i p_k c \lambda})h_k(\lambda) = g(\lambda)
\]
and if $\lambda\in\Lambda_n' = \Lambda_n + \delta_n c^{-1}$,
\begin{align*}
\Phi(g,\,h_1,\,\dots,\,h_N)(\lambda) & = g(\lambda) + \sum_{k=1}^N (1-e^{2\pi i p_k c \lambda})h_k(\lambda) \\
    & =  g(\lambda) + \sum_{k=1}^N (1-e^{2\pi i p_k \delta_n}) h_k(\lambda) 
      = g(\lambda) + \sum_{k=1}^N \overline{A_{n,k}} h_k(\lambda).
\end{align*}

Applying the sampling operator (\ref{eqn:sampling-operator}), we get
\[
\widetilde{R} \, \Phi (g,\,h_1,\,\dots,\,h_N)
= \begin{pmatrix}
    R_{0,0}g \\[0.4em]
    R_{1,0}g + \sum_{k=1}^N \overline{A_{1,k}} R_{1,k} h_k \\[0.4em]
    \vdots \\[0.4em]
    R_{N,0}g + \sum_{k=1}^N \overline{A_{N,k}} R_{N,k} h_k
\end{pmatrix}
\]
and from this we obtain the block matrix representation 
\begin{equation}\label{eqn:block-matrix-rep}
\widetilde{R} \, \Phi 
\begin{pmatrix}
 g \\
 h_1 \\
 \vdots \\
 h_N
\end{pmatrix}
= 
\begin{pmatrix}
 R_{0,0} & 0  & \cdots & 0 \\
 R_{1,0} & \overline{A_{1,1}} R_{1,1} & \cdots & \overline{A_{1,N}} R_{1,N} \\
 \vdots & \vdots & \ddots & \vdots \\
 R_{N,0} & \overline{A_{N,1}} R_{N,1} & \cdots & \overline{A_{N,N}} R_{N,N} 
\end{pmatrix}
\begin{pmatrix}
 g \\
 h_1 \\
 \vdots \\
 h_N
\end{pmatrix} , 
\end{equation}
where all blocks are bounded operators by Remark~\ref{rem:block-matrix-rep}(a).
The invertibility of $A$ does not guarantee the invertibility of $\widetilde R\Phi$, since the operators $R_{n,k}$ 
act on different Paley--Wiener spaces and need not themselves be invertible.  
However, in subsequent sections we will see how additional assumptions on $A$ (Section~\ref{sec:triangular-coupling}) or on the satellite domains (Section~\ref{subsec:special-case}) give invertibility.

\section{Triangular Coupling Matrix}\label{sec:triangular-coupling}

\subsection{Main results}
\label{sec:main-results}

\begin{lemma}\label{lem:invertibility-for-main-result}
Let $c>0$, let $S_1,\ldots,S_N\subset S_0\subset[0,c]$ be positive measure sets, 
and let $\Lambda_n\subset c^{-1}\Z$ be Riesz spectral for $S_n$, $n = 0, \ldots, N$, respectively. 
Suppose that the coupling matrix (\ref{eqn:coupling-matrix}) is triangular and invertible.  Then
    \[
    \widetilde{R}\Phi \colon \mathcal{H} \to \ell_2(\Lambda_0) \oplus \bigoplus_{n=1}^N \ell_2(\Lambda_n')
    \]
is a bounded isomorphism.
\end{lemma}

\begin{proof}
Assume that the coupling matrix is lower triangular and invertible.
    By Remark~\ref{rem:block-matrix-rep}(a), and Lemma~\ref{lem:folding-isomorphism}, $\widetilde{R}\Phi$ is bounded
    and linear.  Suppose that $(\widetilde{R}\Phi)(g,\,h_1,\,\dots,\,h_N)\equiv 0$.  The first row of (\ref{eqn:block-matrix-rep})
    gives $R_{0,0} g = 0$ and since $\Lambda_0$ is Riesz spectral for $S_0$, $g=0$.
    The second row of (\ref{eqn:block-matrix-rep}) implies that $\overline{A_{1,1}}R_{1,1}h_1 = 0$.  
    Since the matrix $A$ is invertible and triangular, we have $A_{1,1}\ne 0$, and since $\Lambda_1'$ is Riesz spectral for $S_1$ by Lemma~\ref{lem:RB-basic-operations}, we get $h_1=0$.
    Continuing in this fashion and using the fact that the diagonal entries of $A$ are nonzero, $h_2\,=\,\cdots\,=\,h_N=0$.
    Hence $\widetilde{R}\Phi$ is injective.

    To see that $\widetilde{R}\Phi$ is surjective, suppose that 
    \[
    \boldb = \{b_\lambda\}_{\lambda\in\Lambda_0\cup\Lambda_1'\cup\cdots\cup\Lambda_N'} 
            \in \ell_2 (\Lambda_0\cup\Lambda_1'\cup\cdots\cup\Lambda_N').
    \] 
    Let $g\in \PW(S_0)$ satisfy $g(\lambda) = b_\lambda$, $\lambda\in\Lambda_0$.
    Next let $h_1\in \PW(S_1)$ satisfy $h_1(\lambda) = \frac{b_\lambda - g(\lambda)}{\overline{A_{1,1}}}$,
    $\lambda\in \Lambda_1'$, and in general, let 
    \[
    h_n(\lambda) = \frac{b_\lambda - g(\lambda) - \sum_{k=1}^{n-1} \overline{A_{n,k}} h_k(\lambda)}
                        {\overline{A_{n,n}}},\ \lambda\in \Lambda_n'.
    \]
    With $(g,\,h_1,\,\dots,\,h_N)$ so defined, it is clear that 
    $(\widetilde{R}\Phi)(g,\,h_1,\,\dots,\,h_N) = \boldb$ and $\widetilde{R}\Phi$ is surjective.

The case when $A$ is upper triangular is similar.
\end{proof}

\begin{theorem}\label{thm:combineTwoRB-general-multiple-sets}
Let $N\in\N$, $\delta_0=p_0=0$, and $\delta_n\in(0,1)$, $p_n\in\Z \setminus \{0\}$ for $1\le n \le N$. 
Assume that the coupling matrix $A$ (\ref{eqn:coupling-matrix})
is triangular with nonzero diagonal entries.  

Let $c>0$, let $S_1,\ldots,S_N\subset S_0\subset[0,c]$ be positive measure sets, and 
let $\Lambda_n\subset c^{-1}\Z$ be Riesz spectral for $S_n$, for each $n = 0, \ldots, N$. 
Let $\pi$ be a permutation of $\{1,\ldots,N\}$ and set $\pi(0)=0$. 
Then for every $J\subset\{0,\ldots,N\}$ containing $0$,
\begin{equation}\label{eqn:rooted-union-permuted}
 E\bigg(\bigcup_{n\in J}(\Lambda_n+\delta_{\pi(n)} c^{-1})\bigg)
 \text{ is a Riesz basis for }
 L^2\bigg(\bigcup_{n\in J}(S_n+p_{\pi(n)} c)\bigg).
\end{equation}
\end{theorem}







\begin{proof}[Proof of Theorem~\ref{thm:combineTwoRB-general-multiple-sets}]
First assume that $\pi$ is the identity permutation.
We will show that for every $J\subset\{0,\ldots,N\}$ containing $0$,
\begin{equation}\label{eqn:rooted-union-without-permuation}
 E \bigg(\bigcup_{n\in J}(\Lambda_n+\delta_n c^{-1})\bigg)
 \text{ is a Riesz basis for }
 L^2 \bigg(\bigcup_{n\in J}(S_n+p_nc)\bigg).
\end{equation}
Note that since $A$ is triangular with nonzero diagonal entries, it is invertible which implies that the
$\delta_n$ and the $p_k$ are distinct (see Remark~\ref{rem:block-matrix-rep}(b)), and hence that the sets 
$\Lambda_n' := \Lambda_n+\delta_n c^{-1}$ are disjoint and the sets $S_n' := S_n+p_nc$ are disjoint
up to null sets. 

First, assume that $J = \{0,\ldots,N\}$.  Since $\Lambda_0$ is Riesz spectral for $S_0$, 
we have from Proposition~\ref{prop:samp-equivalences}(4)
that 
\[
 R_{0,0}:\PW(S_0) \longrightarrow \ell_2(\Lambda_0) )
\]
is a bounded isomorphism, and since each $\Lambda_n'=\Lambda_n+\delta_n c^{-1}$ is Riesz spectral for $S_n$ by Lemma~\ref{lem:RB-basic-operations}, the maps
\[
 R_{n,n}:\PW(S_n) \longrightarrow \ell_2(\Lambda_n')
\quad (1\leq n\leq N)
\]
are bounded isomorphisms. 
For (\ref{eqn:rooted-union-without-permuation}) to hold it is sufficient to show that
\[
\widetilde{R}\colon \PW(\Omega) \to \ell_2(\Lambda_0) \oplus \bigoplus_{n=1}^N \ell_2(\Lambda_n')
   \simeq \ell_2(\Lambda_0\,\cup\,\Lambda_1'\,\cup\,\cdots\,\cup\,\Lambda_N')
\]
is a bounded isomorphism.  By Lemma~\ref{lem:folding-isomorphism}, $\Phi\colon \mathcal{H}\to \PW(\Omega)$
is a bounded isomorphism, and since $A$ is triangular and invertible, Lemma~\ref{lem:invertibility-for-main-result} implies
that $\widetilde{R}\Phi\colon \mathcal{H}\to \ell_2(\Lambda_0\,\cup\,\Lambda_1'\,\cup\,\cdots\,\cup\,\Lambda_N')$ is a bounded
isomorphism.  Therefore,  $\widetilde{R} = (\widetilde{R}\Phi)\Phi^{-1}$  is a bounded isomorphism and 
(\ref{eqn:rooted-union-without-permuation}) follows.

Now, suppose that $J$ is a proper subset of $\{0,\,1,\,\dots,\,N\}$ containing $0$.  If $J=\{0\}$ then 
(\ref{eqn:rooted-union-without-permuation}) holds by assumption.  Otherwise, let $J=\{0,\,n_1,\,\dots,\,n_L\}$
with $0\,<\,n_1\,<\,\cdots\,<\,n_L$. Redefining
\[
\Omega = S_0 \,\cup\,\bigcup_{\ell=1}^L S_{n_\ell}',\ \text{and}\ \mathcal{H} = \PW(S_0)\,\oplus\,\bigoplus_{\ell=1}^L \PW(S_{n_\ell}),
\]
\[
\Phi\colon \mathcal{H}\to \PW(\Omega),\ \text{and}\ \widetilde{R}\colon \PW(\Omega)\to \ell_2(\Lambda_0)\,\oplus\,\bigoplus_{\ell=1}^L \ell_2(\Lambda_{n_\ell}') \simeq \ell_2(\Lambda_0\,\cup\,\Lambda_{n_1}'\,\cup\,\cdots\,\cup\,\Lambda_{n_L}')
\]
as
\[
\Phi(g,\,h_{n_1},\,\dots,\,h_{n_L}) = g + \sum_{\ell=1}^L (1-e^{2\pi ip_{n_\ell} c
(\cdot)})\,h_{n_\ell},\ \text{and}
\]
\[
\widetilde{R}f
= \{f(\lambda)\}_{\lambda\in\Lambda_0}\,\oplus\,\{f(\lambda)\}_{\lambda\in\Lambda_{n_1}'}
\,\oplus\,\cdots\,\oplus\,\{f(\lambda)\}_{\lambda\in\Lambda_{n_L}'}, 
\]
Lemma~\ref{lem:folding-isomorphism} holds by the same argument, and as in
\eqref{eqn:block-matrix-rep} we obtain
the block matrix representation
\[
\widetilde{R} \, \Phi
\begin{pmatrix}
g \\
 h_{n_1} \\
 \vdots \\
 h_{n_L}
\end{pmatrix}
=
\begin{pmatrix}
 R_{0,0} & 0 & \cdots & 0 \\
 R_{n_1,0} & \overline{A_{n_1,n_1}} R_{n_1,n_1} & \cdots & \overline{A_{n_1,n_L}}
R_{n_1,n_L} \\
 \vdots & \vdots & \ddots & \vdots \\
 R_{n_L,0} & \overline{A_{n_L,n_1}} R_{n_L,n_1} & \cdots & \overline{A_{n_L,n_L}}
R_{n_L,n_L}
\end{pmatrix}
\begin{pmatrix}
 g \\
 h_{n_1} \\
 \vdots \\
h_{n_L}
\end{pmatrix}.
\]
Since the coupling matrix $A$ is triangular with nonzero diagonal entries, so is its principal submatrix
\[
A' = [A_{m,\ell}']_{m,\ell=1}^L = \big[1-e^{-2\pi i \delta_{n_m} p_{n_\ell}}\big]_{m,\ell=1}^L .
\]
Therefore, Lemma~\ref{lem:invertibility-for-main-result} holds with $A'$ in place of $A$, by the same argument, and as before, the operator
$\widetilde{R} = (\widetilde{R}\Phi)\Phi^{-1}$ is a bounded isomorphism and
(\ref{eqn:rooted-union-without-permuation}) follows.

To prove \eqref{eqn:rooted-union-permuted}, let $\pi$ be a permutation of $\{1,\ldots,N\}$ and set $\pi(0)=0$. 
By replacing the Riesz spectral pairs $(\Lambda_0, S_0), \ldots , (\Lambda_N, S_N)$ with $(\Lambda_{\pi^{-1}(0)}, S_{\pi^{-1}(0)}), \ldots , (\Lambda_{\pi^{-1}(N)}, S_{\pi^{-1}(N)})$ respectively, we obtain from \eqref{eqn:rooted-union-without-permuation} that for every $J \subset\{0,\ldots,N\}$ containing $0$,
\begin{equation*}
 E \bigg(\bigcup_{n\in J}(\Lambda_{\pi^{-1}(n)}+\delta_n c^{-1})\bigg)
 \text{ is a Riesz basis for }
 L^2 \bigg(\bigcup_{n\in J}(S_{\pi^{-1}(n)}+p_nc)\bigg) , 
\end{equation*}
which, by relabeling $j = \pi^{-1}(n)$, is equivalent to: 
\begin{equation*}
 E \bigg(\bigcup_{j \in \pi^{-1} (J)} (\Lambda_{j}+\delta_{\pi(j)} c^{-1})\bigg)
 \text{ is a Riesz basis for }
 L^2 \bigg(\bigcup_{j \in \pi^{-1} (J)} (S_{j} + p_{\pi(j)} c)\bigg) . 
\end{equation*}
Since $\pi(0) = 0$, choosing an arbitrary set $J \subset \{0, \ldots, N\}$ containing $0$ is equivalent to choosing an arbitrary preimage $\pi^{-1}(J) \subset \{0,\ldots,N\}$ containing $0$. 
This establishes \eqref{eqn:rooted-union-permuted}.
\end{proof}

In the statement of Theorem~\ref{thm:combineTwoRB-general-multiple-sets}, no translation of $S_0$ and $\Lambda_0$ is allowed in \eqref{eqn:rooted-union-permuted}, i.e., $\delta_0=p_0=0$. 
This restriction can be relaxed as follows.

\begin{corollary}\label{cor:S_0-translations-allowed}
Let $N\in\N$, and $0 \leq \delta_n < 1$, $p_n\in\Z$ for $n = 0, \ldots, N$. 
Let $0 \leq \varepsilon_n < 1$ represent $\delta_n-\delta_0$ modulo $1$, and let $q_n = p_n - p_0$ for $n = 0, \ldots, N$. 
Assume that the shifted coupling matrix 
\begin{equation}\label{eqn:matrix-C}
B=[B_{j,k}]_{j,k=1}^N = \big[1-e^{-2\pi i \varepsilon_j q_k}\big]_{j,k=1}^N
\end{equation}
is triangular with nonzero diagonal entries. 

Let $c>0$, let $S_1,\ldots,S_N\subset S_0\subset[0,c]$ be positive measure sets, and let $\Lambda_n\subset c^{-1}\Z$ be a Riesz spectrum for $S_n$, $n = 0, \ldots, N$, respectively.  
Let $\pi$ be a permutation of $\{1,\ldots,N\}$ and set $\pi(0)=0$. 
Then for every $J\subset\{0,\ldots,N\}$ containing $0$,
\begin{equation}\label{eqn:rooted-union-permuted-S_0-translations-allowed}
 E\bigg(\bigcup_{n\in J}(\Lambda_n+\delta_{\pi(n)} c^{-1})\bigg)
 \text{ is a Riesz basis for }
 L^2\bigg(\bigcup_{n\in J}(S_n+p_{\pi(n)} c)\bigg).
\end{equation}
\end{corollary}

\begin{proof}[Proof of Corollary~\ref{cor:S_0-translations-allowed}]
As in Theorem~\ref{thm:combineTwoRB-general-multiple-sets}, invertibility of $B$ implies that the parameters $\delta_n$ are distinct and the numbers $p_n$ are distinct, so the shifted frequency sets lie in distinct lattice cosets, and the translated domains are disjoint up to null sets. 

Fix a permutation $\pi$ with $\pi(0)=0$, let $\widetilde \Lambda_0 = \Lambda_0$, and for $1\leq n\leq N$, let
\[
\widetilde\Lambda_n=
\begin{cases}
 \Lambda_n,&\delta_{\pi(n)}-\delta_0\geq0,\\
 \Lambda_n-c^{-1},&\delta_{\pi(n)}-\delta_0<0.
\end{cases}
\]

Note that $\varepsilon_0 = q_0 = 0$, and that for $1 \leq n \leq N$, $\widetilde\Lambda_n\subseteq c^{-1}\Z$ is Riesz spectral
for $S_n$ by Lemma~\ref{lem:RB-basic-operations}.
Since $B_{n,n}=1-e^{-2 \pi i\varepsilon_n q_n}\neq 0$ for $1 \leq n \leq N$, neither $\varepsilon_n$ nor $q_n$ can be zero. 
Therefore, we have $0 < \varepsilon_n < 1$ and $q_n \in \Z \setminus \{0\}$ for all $1 \leq n \leq N$.

Applying Theorem~\ref{thm:combineTwoRB-general-multiple-sets} to the Riesz spectral pairs $(\widetilde\Lambda_0, S_0), \ldots , (\widetilde\Lambda_N, S_N)$, with parameters $\varepsilon_n$ and $q_n$, we obtain that 
for every $J\subset\{0,\ldots,N\}$ containing $0$,
\begin{equation*}
 E\bigg(\bigcup_{n\in J}(\widetilde\Lambda_n + \varepsilon_{\pi(n)} c^{-1})\bigg)
 \text{ is a Riesz basis for }
 L^2\bigg(\bigcup_{n\in J}(S_n+q_{\pi(n)} c)\bigg).
\end{equation*}
Note that since 
\[
\varepsilon_n
= \begin{cases}
    \delta_n-\delta_0 & \text{if } \delta_n-\delta_0 \geq 0 \\ 
    \delta_n-\delta_0 + 1 & \text{if } \delta_n-\delta_0 < 0 , 
\end{cases}
\]
we have 
\begin{equation*}
 \bigcup_{n\in J}(\widetilde\Lambda_n + \varepsilon_{\pi(n)} c^{-1})
 = 
 \bigcup_{n\in J} \left( \Lambda_n + (\delta_{\pi(n)} - \delta_0) c^{-1} \right)
 = 
 \bigg(\bigcup_{n\in J} \Lambda_n + \delta_{\pi(n)}c^{-1} \bigg) - \delta_0 c^{-1},
\end{equation*}
and
\begin{equation*}
 \bigcup_{n\in J}(S_n+q_{\pi(n)} c)
 = 
 \bigcup_{n\in J} (S_n+p_{\pi(n)} c - p_0 c)
 = 
 \bigg(\bigcup_{n\in J} S_n+p_{\pi(n)} c \bigg) - p_0 c .  
\end{equation*}
Using Lemma~\ref{lem:RB-basic-operations}, we obtain that for every $J\subset\{0,\ldots,N\}$ containing $0$,
\[
 E\bigg(\bigcup_{n\in J}(\Lambda_n+\delta_{\pi(n)} c^{-1})\bigg)
 \text{ is a Riesz basis for }
 L^2\bigg(\bigcup_{n\in J}(S_n+p_{\pi(n)} c)\bigg) , 
\]
which is precisely \eqref{eqn:rooted-union-permuted-S_0-translations-allowed}. 
\end{proof}

Setting $N=1$ in Theorem~\ref{thm:combineTwoRB-general-multiple-sets}, we immediately obtain the following result 
which combines two Riesz spectral pairs $(\Lambda_0, S_0)$ and $(\Lambda_1, S_1)$ with a translation in the latter. 

\begin{corollary}\label{thm:combineTwoRB-general-two-sets}
Let $c>0$, let $S_1\subset S_0\subset[0,c]$ be positive measure sets, and let $\Lambda_n\subset c^{-1}\Z$ be a Riesz spectrum for $S_n$, $n=0,1$, respectively. 
If $p\in\Z \setminus \{0\}$, $0<\delta<1$, and $p\delta\notin\Z$, then 
$E\big(\Lambda_0\cup(\Lambda_1+\delta c^{-1})\big)$ is a Riesz basis for $L^2\big(S_0\cup(S_1+pc)\big)$.
\end{corollary}

\noindent Proposition~\ref{cor:explicit-parameters}(a) below gives an explicit choice of parameters $\delta_n$ and $p_n$
when the $p_n$ grow geometrically and the $\delta_n$ shrink geometrically.  By applying 
Corollary~\ref{thm:combineTwoRB-general-two-sets} repeatedly, 
this choice of parameters extends
to the case where the spectral sets do not come from the same lattice. 

\begin{corollary}\label{cor:dyadic-varying}
Fix an integer $a\geq2$. Let $c>0$, $N\in\N$, and let $S_1,\ldots,S_N\subset S_0\subset[0,c]$ be positive measure sets. 
Assume that $\Lambda_0\subset c^{-1}\Z$ is a Riesz spectrum for $S_0$, and that $\Lambda_n\subset a^{1-n} c^{-1} \Z$ is a Riesz spectrum for $S_n$, $n = 1 , \ldots, N$, respectively.  
Let $\Lambda_0'=\Lambda_0$, $S_0'=S_0$, and $\Lambda_n'=\Lambda_n+ a^{-n} c^{-1}$, $S_n'=S_n+a^{n-1}c$ for $n = 1 , \ldots, N$.  
Then for every $J\subset\{0,\ldots,N\}$ containing $0$,
\begin{equation}\label{eqn:rooted-union-geometric}
 E\bigg(\bigcup_{n\in J} \Lambda_n' \bigg)
 \text{ is a Riesz basis for }
 L^2\bigg(\bigcup_{n\in J} S_n' \bigg).
\end{equation}
\end{corollary}


\begin{proof}
We prove \eqref{eqn:rooted-union-geometric} by induction on $|J|$.  
The case $J=\{0\}$ is trivial, since $E( \Lambda_0 )$ is a Riesz basis for $L^2( S_0 )$ by assumption. 
The case $J = \{ 0, n_1 \}$ with $n_1 \in \{1,\ldots,N\}$ follows immediately from Corollary~\ref{thm:combineTwoRB-general-two-sets} with interval length $a^{n_1-1}c$, $p=1$, and $\delta = a^{-1}$,
since $S_{n_1} \subset S_0 \subset [0,a^{n_1-1}c]$ and $\Lambda_0, \Lambda_{n_1} \subset a^{1-n_1} c^{-1} \Z$.

Now, we will assume that \eqref{eqn:rooted-union-geometric} holds for $J = \{ 0, n_1, \ldots, n_K \}$ with 
$1 \leq n_1 < \ldots < n_K < n_{K+1} \leq N$, 
and then show that \eqref{eqn:rooted-union-geometric} holds also for 
$J = \{ 0, n_1, \ldots, n_K, n_{K+1} \}$. 
Since 
\begin{align*}
&S_{n_{K+1}} \subset S_0 \subset S_0' \cup \bigcup_{j=1}^K S_{n_j}' \subset [0, c + a^{n_K-1}c] \subset [0, a^{n_{K+1}-1}c] , \\
&\Lambda_0' \cup \bigcup_{j=1}^K \Lambda_{n_j}' \subset a^{1-n_{K+1}} c^{-1} \Z, 
\quad \Lambda_{n_{K+1}} \subset a^{1-n_{K+1}} c^{-1} \Z , 
\end{align*}
we can apply Corollary~\ref{thm:combineTwoRB-general-two-sets} to the Riesz spectral pairs $(\Lambda_0' \cup \bigcup_{j=1}^K \Lambda_{n_j}', S_0' \cup \bigcup_{j=1}^K S_{n_j}' )$ and $( \Lambda_{n_{K+1}} , S_{n_{K+1}} )$ 
with interval length $a^{n_{K+1}-1}c$, $p=1$, and $\delta = a^{-1}$, 
which yields the Riesz spectral pair
\[
\begin{split}
&\bigg( \Lambda_0' \cup \bigcup_{j=1}^K \Lambda_{n_j}' \cup ( \Lambda_{n_{K+1}} + a^{-n_{K+1}} c^{-1} ), \, S_0' \cup \bigcup_{j=1}^K S_{n_j}' \cup (S_{n_{K+1}} + a^{n_{K+1}-1}c ) \bigg) \\
&= \bigg(\Lambda_0' \cup \bigcup_{j=1}^{K+1} \Lambda_{n_j}', \, S_0' \cup \bigcup_{j=1}^{K+1} S_{n_j}' \bigg) ,
\end{split}
\]
establishing the induction step. 
Hence, \eqref{eqn:rooted-union-geometric} holds for every $J\subset\{0,\ldots,N\}$ containing $0$. 
\end{proof}

It should be noted that Corollary~\ref{thm:combineTwoRB-general-two-sets} is a special case of \cite[Theorem~1]{Le22-unions}, viz.  
\begin{theorem}[{\cite[Theorem~1]{Le22-unions}}]
\label{thm:le22-theorem1}
Let $S_1,\,S_2\subseteq\R$ be disjoint bounded measurable sets with $S_1+a\subseteq S_2$ for some $a\in\R\setminus\{0\}$. 
If there exist sets $\Lambda_1 \subseteq \R\setminus \frac1a\Z$ and $\Lambda_2\subset \frac1a\Z$ with $\dist(\Lambda_1,\,\frac1a\Z) > 0$ 
such that for each $\ell = 1,\,2$, the system $E(\Lambda_\ell)$ is a Riesz basis for $L^2(S_\ell)$, then $E(\Lambda_1\,\cup\,\Lambda_2)$ 
is a Riesz basis for $L^2(S_1\,\cup\, S_2)$.
\end{theorem}

\begin{remark}
\label{rem:iteration-Lee}

In fact, the conclusion of
Theorem~\ref{thm:combineTwoRB-general-multiple-sets} follows inductively from Theorem~\ref{thm:le22-theorem1}.
We give the argument for the identity permutation and lower triangular coupling matrix $A$.  We start the induction 
with the observation that $\Lambda_0$ is Riesz spectral for $S_0$. Let $1\le k\le N$, and recall from Lemma~\ref{lem:RB-basic-operations} that $\Lambda_k'=\Lambda_k+\delta_k c^{-1}$ is Riesz spectral for $S_k$. 
Let
\[
 U_{k-1}=S_0\cup\bigcup_{j=1}^{k-1}(S_j+p_jc),\quad
 \Sigma_{k-1}=\Lambda_0\cup
                    \bigcup_{j=1}^{k-1}\Lambda_j'
\]
and suppose that $\Sigma_{k-1}$ is a Riesz spectrum
for $U_{k-1}$. Let $V_k=S_k+p_kc$.  Then $V_k$ is disjoint from $U_{k-1}$ (up to null sets)
and  $V_k - p_k c=S_k\subset S_0\subset U_{k-1}$.
Lower triangularity of $A$ gives $p_k\delta_j\in\Z$ for $j<k$, so that $\delta_j = m/p_k$ for some $m\in\Z$.
Hence for $j<k$
\[
\Lambda_j' \subseteq c^{-1}\Z + c^{-1}\delta_j = c^{-1}\Z + \frac{m}{p_k c} = (p_k c)^{-1}(p_k\Z + m)
\subset (p_kc)^{-1}\Z,
\]
and so $\Sigma_{k-1}\subset (p_kc)^{-1}\Z$.
The nonzero diagonal entry gives $p_k\delta_k\notin\Z$ so that
\begin{align*}
 \dist(\Lambda_k',(p_kc)^{-1}\Z) & \ge \dist(c^{-1}\Z + \delta_k c^{-1}, (p_k c)^{-1}\Z)  \\
 & = c^{-1}\,\dist(\Z+\delta_k, \frac{1}{p_k}\Z) \\
 & = c^{-1}\,\dist(\delta_k,  \frac{1}{p_k}\Z) \\
 & =(|p_k|c)^{-1}\, \dist(p_k\delta_k,\Z)>0.
\end{align*}
Also, $\Lambda_k'$ is a Riesz spectrum for $V_k$ by Lemma~\ref{lem:RB-basic-operations}. 
Therefore, Theorem~\ref{thm:le22-theorem1} applies with $a=-p_kc$, with its first domain ($S_1$)
equal to $V_k$ and its second domain ($S_2$) equal to $U_{k-1}$, which gives the induction step.

For a rooted subunion, that is, for a union over an index set $J\subseteq\{0,\,1,\,\dots,\,N\}$ with $0\in J$,
the same induction can be performed only over the indices in $J$ in increasing order. 
Relabeling the spectral pairs gives the stated permutation freedom.

\end{remark} 


\subsection{Explicit parameters and necessary conditions}




\begin{proposition}
\label{cor:explicit-parameters}
Let $N\in\N$, $\delta_0=p_0=0$, and let $p_n , \delta_n$ be chosen by either of the following. 
\begin{itemize}
    \item[(a)] 
    Fix an integer $a\geq2$, and let $\delta_n=a^{-n}$ and $p_n=a^{n-1}$ for $n = 1, \ldots, N$. 

    \item[(b)] 
    Fix distinct primes $q_1,\ldots,q_N$, and let $\delta_n=1/q_n$ and $p_n=\prod_{\ell<n} q_\ell$, where the empty product is defined as $1$.


   
\end{itemize}

Under such choice of parameters, the coupling matrix $A$ (\ref{eqn:coupling-matrix}) is lower triangular with nonzero diagonal entries,
and consequently the conclusion of Theorem~\ref{thm:combineTwoRB-general-multiple-sets} holds.  
\end{proposition}


\begin{proof}
(a) If $j < k$, then $\delta_j p_k=a^{k-j-1}$ is an integer; if $j \geq k$, then $0 < \delta_j p_k < 1$. Hence the matrix $A$ is lower triangular and every diagonal entry is $1-e^{-2\pi i/a} \neq 0$. \\
(b) If $j < k$, then $\delta_j p_k=\prod_{\ell<k, \ell \neq j} q_\ell$ is an integer; if $j \geq k$, then $\delta_j p_k = \left( \prod_{\ell<k} q_\ell \right) \! / q_j$ is not an integer. 
Hence the matrix $A$ is lower triangular with nonzero diagonal entries.  
\end{proof}

\begin{remark}
\label{rem:triangular-spread}
\noindent (a).  Lower triangularity forces
$\delta_1,\ldots,\delta_{N-1}$ to be rational, but places no such restriction
on $\delta_N$. For example, with $N=2$, $(p_1,p_2)=(1,2)$ and
$(\delta_1, \delta_2)=(1/2,\sqrt2/2)$, the coupling matrix $A$ is lower triangular with nonzero
diagonal. 

\smallskip\noindent (b).  Lower triangularity also forces spatial spread
of the sets $S_k+p_kc$ in Theorem~\ref{thm:combineTwoRB-general-multiple-sets}.
In particular, we must have 
\[
 \max_{1\leq n\leq N}|p_n|\geq 2^{N-1}.
\]
To see this, first assume that $A$ is lower triangular. If $N=1$, then the result holds since $p_1\ne0$.
If $N\geq2$, then for $j<N$, the relation $\delta_jp_{j+1}\in\Z$ shows that $\delta_j=r_j/s_j$ is rational in lowest terms, with $s_j\geq2$ because $0<\delta_j<1$. 
Let $L_0=1$ and $L_j=\operatorname{lcm}(s_1,\ldots,s_j)$ for $1\leq j<N$.
Then triangularity implies that for $j<k$, $\delta_j p_k = r_j p_k / s_j \in \Z$, so that $s_j\mid p_k$.
In particular, $L_{j-1}\mid p_j$, whereas the nonzero diagonal entry $A_{j,j}$ means that $\delta_jp_j\notin\Z$, that is, $s_j\nmid p_j$.
Then $s_j\nmid L_{j-1}$, so that $L_j/L_{j-1}$ is an integer at least $2$ for $1\le j<N$, and therefore $L_{N-1}\geq2^{N-1}$. Also $L_{N-1}\mid p_N$ and $p_N\ne0$, and hence
\[
 |p_N|\geq L_{N-1}\geq 2^{N-1}.
\]
For an upper
triangular matrix, reverse the indices; the corresponding
bound is $|p_1|\geq2^{N-1}$. 

No rationality assumption on the final shift in the lower triangular ordering is needed.
The bound for $\max_n|p_n|$ is attained by choosing
$a=2$ in Proposition~\ref{cor:explicit-parameters}(a). Because
$S_n\subset S_0$, the set $\cup_{n=0}^N (S_n+p_nc)$ contains both
$S_n\subseteq [0,c]$ and $S_n+p_nc$ up to null sets. Any interval containing
that union has length at least
$c\max_n|p_n|\geq 2^{N-1}c$. This is a cost of the
triangular construction, not a restriction on all
common-domain constructions.
\end{remark}

\begin{example}
\label{ex:N3-parameters}
\rm
(a) Choosing $a=2$ and $N=3$ in Proposition~\ref{cor:explicit-parameters}(a) gives
$(\delta_1,\delta_2,\delta_3)=(1/2,1/4,1/8)$, 
$(p_1,p_2,p_3)=(1,2,4)$, 
and 
\[
A=\begin{pmatrix}
 2 & 0 & 0 \\
 1-e^{-\pi i/2} & 2 & 0\\
 1-e^{-\pi i/4} & 1-e^{-\pi i/2} & 2
 \end{pmatrix}.
\]
(b) Choosing $q_1 = 2$, $q_2 = 3$, $q_3 = 5$ in Proposition~\ref{cor:explicit-parameters}(b)
gives $(\delta_1,\delta_2,\delta_3) = (\frac{1}{2},\frac{1}{3},\frac{1}{5})$, $(p_1,p_2,p_3) = (1,2,6)$, 
and 
\[
A=
\begin{pmatrix}
1-e^{- 2\pi i /2} &  0 & 0  \\
1-e^{- 2\pi i /3}  &  1-e^{-4\pi i /3} & 0  \\
1-e^{- 2\pi i /5}  &  1-e^{-4\pi i /5} & 1-e^{-12\pi i /5} 
\end{pmatrix} . 
\]
\end{example}

The following example shows that the condition $0 \in J$ in \eqref{eqn:rooted-union-permuted} cannot be removed. 

\begin{example}
\label{ex:root-condition-essential}
With $N=2$, $\delta_1=1/3$, $\delta_2=5/6$, $p_1=1$, $p_2=3$, the matrix
\[
 A=\begin{pmatrix}1-e^{-2\pi i/3}&0\\1-e^{-5\pi i/3}&2\end{pmatrix}
\]
is lower triangular and invertible. 
Let $c=1$, $\Lambda_0=\Lambda_1=\Lambda_2=\Z$, and $S_0=S_1=S_2=[0,1]$. 
Since $E(\Z)$ is an orthogonal basis for $L^2[0,1]$, the hypothesis of Theorem~\ref{thm:combineTwoRB-general-multiple-sets} is fulfilled, and thus \eqref{eqn:rooted-union-permuted} holds for every $J\subset\{0,1,2\}$ containing $0$, with any permutation $\pi$ of $\{1,\ldots,N\}$ and $\pi(0)=0$. In particular, for the full set $J=\{0,1,2\}$ we see that $E\big( \Z \cup (\Z+1/3)\cup(\Z+5/6)\big)$ is a Riesz basis for $L^2 ([0,1] \cup [1,2]\cup[3,4])$. 
However, \eqref{eqn:rooted-union-permuted} does not hold for $J = \{1,2\}$, since $E\big((\Z+1/3)\cup(\Z+5/6)\big)$ is incomplete in $L^2 ([1,2]\cup[3,4])$. Indeed, the nonzero function
$f=e^{-4\pi i/3}\chi_{[1,2]}-\chi_{[3,4]}$
satisfies, for $n\in\Z$ and $\delta\in\{1/3,5/6\}$,
\begin{align*}
 \ip{f}{e^{2\pi i(n+\delta)(\cdot)}}_{L^2([1,2] \cup [3,4])}
 &=\left(e^{-4\pi i/3}-e^{-4\pi i\delta}\right)
     \int_1^2e^{-2\pi i(n+\delta)x}\,dx=0.
\end{align*} 
This shows that even invertibility of all principal submatrices of $A$ does not guarantee the Riesz basis property for satellite-only unions. Therefore, the root domain needs to be included in the unions. 
\end{example}









\subsection{Extension to higher dimensions}
\label{sec:higher-dimensional}

The construction in Theorem~\ref{thm:combineTwoRB-general-multiple-sets} extends to a fundamental cell of an arbitrary full-rank lattice. No product structure is required for the component domains or spectra. In this subsection, we use
$E(\Lambda)=\{e^{2\pi i\langle\lambda,\cdot\rangle}:\lambda\in\Lambda\}$ and interpret the Fourier transform and the spaces $\PW(S)$ in $\R^d$.
The characterizations in Proposition~\ref{prop:samp-equivalences}(1)-(4) (Section~\ref{sec:prelim}) hold in $\R^d$ with the same proof.

\begin{proposition}\label{prop:higher-dimensional}
Let $d,N\in\N$, let $C$ be an invertible real $d\times d$ matrix, and let $Q=C[0,1]^d$. Let $S_1,\ldots,S_N\subset S_0\subset Q$ be measurable sets with positive measure, and let $\Lambda_n\subset C^{-T}\Z^d$ be Riesz spectral for $S_n$, $n=0,\ldots,N$.
Set $\delta_0=p_0=0$, choose $p_n\in\Z^d \setminus \{0\}$ and $\delta_n\in[0,1)^d \setminus \{0\}$ for $n=1,\ldots,N$, and define
\[
 A=\big[1-e^{-2\pi i\langle p_k,\delta_j\rangle}\big]_{j,k=1}^N.
\]
If $A$ is triangular with nonzero diagonal entries after a simultaneous permutation of its rows and columns, then
\[
 E\left(\bigcup_{n\in J}(\Lambda_n+C^{-T}\delta_n)\right)
 \text{ is a Riesz basis for }
 L^2\left(\bigcup_{n\in J}(S_n+Cp_n)\right)
\]
for every $J\subset\{0,\ldots,N\}$ containing $0$.
\end{proposition}

\begin{proof}
After relabeling the indices, and reversing their order if necessary, we may assume that $A$ is lower triangular. Invertibility of $A$ implies that the vectors $p_n$ are distinct and that the vectors $\delta_n$ are distinct, including index $0$. Hence, the translated domains are pairwise disjoint up to null sets, and the shifted spectra lie in distinct cosets of the dual lattice.

Set $\Lambda_j' =\Lambda_j+C^{-T}\delta_j$ and $\Omega=\bigcup_{n=0}^N(S_n+Cp_n)$. The folding map
\[
 \Phi(g,h_1,\ldots,h_N)(x)
 =g(x)+\sum_{k=1}^N(1-e^{2\pi i\langle C p_k,x\rangle})h_k(x)
\]
is a bounded isomorphism from $\PW(S_0)\oplus\bigoplus_{k=1}^N\PW(S_k)$ onto $\PW(\Omega)$. Indeed, its inverse is obtained by Fourier restriction and translation:
\[
 \widehat h_k(\omega)=-\widehat f(\omega+Cp_k)\chi_{S_k}(\omega),\quad
 \widehat g=\widehat f\chi_{S_0}-\sum_{k=1}^N\widehat h_k.
\]

For $0\leq j,k\leq N$, let
\[
 R_{j,k}:\PW(S_k)\longrightarrow\ell_2(\Lambda_j' ), \quad
 h \mapsto \{h(\lambda)\}_{\lambda \in \Lambda_j' }.
\]
The normalized exponentials with frequencies in any coset of $C^{-T}\Z^d$ form an orthonormal basis for $L^2(Q)$. Extending $\widehat h$ by zero to $Q$ and applying Parseval's identity therefore gives
\[
 \|R_{j,k}h\|_{\ell_2(\Lambda_j' )}^2
 \leq |\det C|\,\|h\|_2^2,\quad h\in\PW(S_k).
\]
Thus, every $R_{j,k}$ is bounded, and each diagonal map $R_{j,j}$ is a bounded isomorphism by assumption.

For $m\in\Z^d$, we have
\[
 \langle Cp_k,C^{-T}(m+\delta_j)\rangle
 =\langle p_k,m+\delta_j\rangle.
\]
Consequently, sampling $\Phi(g,h_1,\ldots,h_N)$ on $\Lambda_0'$ gives $R_{0,0}g$, whereas sampling on $\Lambda_j'$, $j \geq 1$, gives
\[
 R_{j,0}g+\sum_{k=1}^N\overline{A_{j,k}}R_{j,k}h_k.
\]
This is a lower triangular block operator with invertible diagonal blocks $R_{0,0}$ and $\overline{A_{j,j}}R_{j,j}$, $j=1,\ldots,N$.  
As in the proof of
Lemma~\ref{lem:invertibility-for-main-result}, forward substitution shows that it is a bounded isomorphism. 
Since $\Phi$ is also a bounded isomorphism, the sampling characterization of exponential Riesz bases proves the assertion for the full union.

For a set $J$ containing $0$, restrict the same argument to the indices in $J$. The corresponding principal submatrix remains lower triangular with nonzero diagonal entries. This proves the assertion for every such $J$; the case $J=\{0\}$ follows directly from the hypotheses.
\end{proof}

For example, for any integer $a\geq2$, the choices $p_n=a^{n-1}e_1$ and $\delta_n=a^{-n}e_1$, $n=1,\ldots,N$, give a lower triangular matrix with nonzero diagonal entries, where $e_1=(1,0,\ldots,0)\in\R^d$. Taking $C=cI_d$ gives the corresponding result on the cube $[0,c]^d$.

\section{Invertible Coupling Matrix:  The Case \texorpdfstring{$S_1=\cdots=S_N$}{S1=...=SN}}
\label{subsec:special-case}

In this section, we weaken the triangularity assumption on the coupling matrix to simple invertibility,
and we assume that the satellite domains satisfy $S_1\,=\,\cdots\,=\,S_N$.  The root domain $S_0$ need not 
coincide with these domains.

\subsection{Coincident root and satellite domains: The phase matrix}\label{sec:phase_matrix}

Proposition~\ref{prop:common-domain} characterizes the Riesz basis property for every subunion in terms of a finite matrix
when the root domain coincides with the satellite domains.  See also 
\cite{DC19,Le22-unions} for related constructions on unions of translates.
The finite matrix in question is called the \emph{phase matrix} and is defined below.

\begin{definition}\label{def:phase-matrix}
Let $N\in\N$ be given. For $0\le n\le N$, let $\delta_n\in [0,1)$ be distinct, and let
$p_n\in\Z$ be distinct. For any nonempty $J\subseteq \{0,\,1,\,\dots,\,N\}$, define the \emph{phase matrix} $M_J$ by
\[
M_J = \big[e^{2\pi i \delta_j p_k}\big]_{j,k\in J} ,
\]
whose rows are indexed by $\delta_j$ and whose columns are indexed by $p_k$, as for the coupling matrix \eqref{eqn:coupling-matrix}.
\end{definition}

The following lemma relates the phase matrix to the coupling matrix.

\begin{lemma} 
\label{lem:coupling-phase-matrix}
For $N\in\N$, let $\delta_0 = p_0 = 0$ and let $\delta_n , p_n \in \R$ for $1\le n\le N$. 
Let $K\subseteq\{1,\,\dots,\,N\}$ be nonempty with $K=\{n_1,\,\dots,\,n_L\}$, let $J=\{0\}\,\cup\, K$ be ordered with $0$ first, and let
\[
M_J=\big[e^{2\pi i\delta_jp_k}\big]_{j,k\in J} \quad\text{and}\quad
A_K=\big[1-e^{-2\pi i\delta_jp_k}\big]_{j,k\in K}
\]
be the phase matrix and the coupling matrix for these parameters. 
Then 
\begin{itemize}
\item[{\rm (a)}] $M_J$ is invertible if and only if $A_K$ is invertible. 
\item[{\rm (b)}] We have
\begin{equation}\label{eqn:rooted-determinant-identity}
 \det M_J
 =(-1)^{|K|}\,\overline{\det A_K}.
\end{equation}
\end{itemize}
\end{lemma}

\begin{proof}
With $\delta_0 = p_0 = 0$, and with $J$ ordered with $0$ first, $M_J$ becomes \begin{equation}
 M_J = \big[e^{2\pi i \delta_j p_k}\big]_{j,k\in J}
  = \begin{pmatrix}
    1 & 1 & 1 & \cdots & 1 \\
1 & e^{2\pi i \delta_{n_1} p_{n_1}} & e^{2\pi i \delta_{n_1} p_{n_2}} & \cdots &
e^{2\pi i \delta_{n_1} p_{n_L}} \\[0.4em]
    1 & e^{2\pi i \delta_{n_2} p_{n_1}} & e^{2\pi i \delta_{n_2} p_{n_2}} & \cdots &
e^{2\pi i \delta_{n_2} p_{n_L}} \\[0.4em]
     &                 & \vdots             &                     \\[0.4em]
    1 & e^{2\pi i \delta_{n_L} p_{n_1}} & e^{2\pi i \delta_{n_L} p_{n_2}} & \cdots &
e^{2\pi i \delta_{n_L} p_{n_L}}
  \end{pmatrix} ,
\end{equation}
and subtracting the first column from the others gives
\[
\begin{pmatrix}
  1 & 0 & 0 & \cdots & 0 \\
    1 & e^{2\pi i \delta_{n_1} p_{n_1}} - 1 & e^{2\pi i \delta_{n_1} p_{n_2}} - 1 &
\cdots & e^{2\pi i \delta_{n_1} p_{n_L}} - 1 \\[0.4em]
    1 & e^{2\pi i \delta_{n_2} p_{n_1}} - 1 & e^{2\pi i \delta_{n_2} p_{n_2}} - 1 &
\cdots & e^{2\pi i \delta_{n_2} p_{n_L}} - 1 \\[0.4em]
&                 & \vdots             &                     \\[0.4em]
    1 & e^{2\pi i \delta_{n_L} p_{n_1}} - 1 & e^{2\pi i \delta_{n_L} p_{n_2}} - 1 &
\cdots & e^{2\pi i \delta_{n_L} p_{n_L}} - 1
\end{pmatrix}
=  \begin{pmatrix}
1 & 0 \\
\mathbf{1}&-\overline{A_K}
 \end{pmatrix} ,
\]
where $\mathbf{1}$ denotes the column vector of ones in $\C^L$.
The matrix on the right-hand side is block lower triangular, so its determinant is given by 
$\det\big(-\overline{A_K}\big)=(-1)^{|K|}\,\overline{\det A_K}$. 
This proves {\rm (b)}, and {\rm (a)} follows from {\rm (b)}. 
\end{proof}

\begin{proposition}
\label{prop:common-domain}
Let $N\in\N$, $c>0$ be given, and let $S\subset[0,c]$ be a measurable set with positive measure.  For $1\le n\le N$, let 
$\Lambda_n\subset c^{-1}\Z$ be a Riesz spectrum for $S$ with bounds $\alpha_n,\beta_n$.  
Let $p_n\in\Z$ be distinct, and 
let $\delta_n\in[0,1)$ be distinct.  For a nonempty set $J = \{n_1,\, n_2,\,\dots,\,n_L\}\subseteq \{1,\,\dots,\,N\}$, 
the phase matrix is given by
\[
M_J = \big[e^{2\pi i\delta_j p_k}\big]_{j,\,k\in J} 
= \begin{pmatrix}
    e^{2\pi i \delta_{n_1} p_{n_1}} & e^{2\pi i \delta_{n_1} p_{n_2}} & \cdots & e^{2\pi i \delta_{n_1} p_{n_L}} \\[0.4em]
    e^{2\pi i \delta_{n_2} p_{n_1}} & e^{2\pi i \delta_{n_2} p_{n_2}} & \cdots & e^{2\pi i \delta_{n_2} p_{n_L}}  \\[0.4em]
 
          &                                 &  \vdots                         &                                          \\[0.4em]
    e^{2\pi i \delta_{n_L} p_{n_1}} & e^{2\pi i \delta_{n_L} p_{n_2}} & \cdots & e^{2\pi i \delta_{n_L} p_{n_L}}
\end{pmatrix}  
\]
Then
\[
E\bigg(\bigcup_{j\in J}(\Lambda_j+\delta_j c^{-1})\bigg)\ \text{is a Riesz basis for}\
L^2\bigg(\bigcup_{k\in J}(S+p_kc)\bigg)
\]
if and only if $M_J$ is invertible.  
In this case, the associated Riesz bounds (not necessarily optimal) are given by
\begin{equation}\label{eqn:common-domain-bounds}
 \left(\min_{j\in J}\alpha_j\right)\sigma_{\min}(M_J)^2,
 \quad
 \left(\max_{j\in J}\beta_j\right)\sigma_{\max}(M_J)^2,
\end{equation}
where $\sigma_{\min}(M_J)$ and $\sigma_{\max}(M_J)$ denote the smallest and largest singular values of $M_J$, respectively.
\end{proposition}

\begin{proof}
The proof proceeds similarly to that of Theorem~\ref{thm:combineTwoRB-general-multiple-sets}.  
By renaming indices in $J$, assume for convenience of notation that $J=\{1,\,2,\,\dots,\,L\}$.  Let $\Omega_J = \bigcup_{k\in J}(S+p_kc)$
and let $\displaystyle{\mathcal{H} = \bigoplus_{j\in J} \PW(S)}$.  Define 
\[
\Phi\colon \mathcal{H} \to \PW(\Omega_J);
\quad \bh = (h_1,\,h_2,\,\dots,\, h_L) \mapsto \sum_{j=1}^L e^{2\pi i p_j c (\cdot)}\,h_j(\cdot).
\]
Since the sets $S+p_kc$, $k\in J$, are pairwise disjoint up to null sets, and since the Fourier transform of 
$e^{2\pi i p_j c (\cdot)}\,h_j(\cdot)$ is $\widehat{h_j}(\cdot - p_j c)$,
\begin{align*}
\|\Phi&(h_1,\,h_2,\,\dots,\, h_L)\|^2_{\PW(\Omega_J)} 
 = \bigg\|\sum_{j=1}^L e^{2\pi i p_j c (\cdot)}\,h_j\bigg\|^2_{\PW(\Omega_J)} 
= \bigg\|\sum_{j=1}^L \widehat{h_j}(\cdot - p_j c)\bigg\|^2_{L^2(\Omega_J)} \\ 
& = \sum_{j=1}^L \|\widehat{h_j}\|^2_{L^2(S)} 
 = \sum_{j=1}^L \|h_j\|^2_{\PW(S)} = \|(h_1,\,h_2,\,\dots,\, h_L)\|^2_{\mathcal{H}}.
\end{align*}
Hence $\Phi$ is an isometry.  Further note that if $f\in \PW(\Omega_J)$, then defining $h_j$ by
$\widehat{h_j}(\cdot) = \widehat{f}(\cdot + p_j c)\,\chi_S(\cdot)$ implies that 
$\Phi((h_1,\,h_2,\,\dots,\, h_L)) = f$.  Therefore, $\Phi$ is an isometric isomorphism of $\mathcal{H}$ onto $\PW(\Omega_J)$.

Let $\Lambda_j' = \Lambda_j + \delta_j c^{-1}$, which are pairwise disjoint since $\delta_j$ are distinct. 
For each $j\in J$, let $R_j$ be the sampling operator
\[
R_j\colon f \mapsto \{f(\lambda)\}_{\lambda\in \Lambda_j'} ,
\]
which we apply to functions in $\PW(\Omega_J)$ as well as to functions in $\PW(S)$. Since each $\Lambda_j'$ is a Riesz spectrum for $S$ by Lemma~\ref{lem:RB-basic-operations}, each $R_j$
is a bounded isomorphism from $\PW(S)$ onto $\ell_2(\Lambda_j')$ by Proposition~\ref{prop:samp-equivalences}(4).
Finally, define 
\[
\widetilde{R}\colon \PW(\Omega_J) \to \bigoplus_{j\in J} \ell_2(\Lambda_j'); \quad f \mapsto \big(R_1 f,\, R_2 f,\,\dots,\, R_L f\big).
\]
We can write the operator $\widetilde{R}\Phi \colon \mathcal{H} \to \bigoplus_{j\in J} \ell_2(\Lambda_j')$ in block matrix form as follows. 
Note that since $\Lambda_j \subseteq c^{-1}\Z$ for $1\le j\le L$, we have 
$e^{2\pi i p_k c \lambda} = e^{2\pi i \delta_j p_k}$ for $\lambda\in\Lambda_j'$, $1\le j\le L$, $1\le k\le L$.
Hence $R_j\big(e^{2\pi i p_k c (\cdot)} h_k\big) = e^{2\pi i \delta_j p_k} R_j h_k$ for $h_k\in \PW(S)$, and therefore
\begin{align*}
\widetilde{R}\Phi\begin{pmatrix} h_1 \\[0.4em] h_2 \\[0.4em] \vdots \\[0.4em] h_L\end{pmatrix} 
  &=  \begin{pmatrix}
      R_1\big(\sum_{k=1}^L e^{2\pi i p_k c (\cdot)} h_k\big) \\[0.4em]
      R_2\big(\sum_{k=1}^L e^{2\pi i p_k c (\cdot)} h_k\big) \\[0.4em]
      \vdots \\[0.4em]
      R_L\big(\sum_{k=1}^L e^{2\pi i p_k c (\cdot)} h_k\big)
  \end{pmatrix}
  =  \begin{pmatrix}
      \sum_{k=1}^L e^{2\pi i \delta_1 p_k} R_1 h_k \\[0.4em]
      \sum_{k=1}^L e^{2\pi i \delta_2 p_k} R_2 h_k \\[0.4em]
      \vdots \\[0.8em]
      \sum_{k=1}^L e^{2\pi i \delta_L p_k} R_L h_k 
  \end{pmatrix} \\[0.8em]
  &=  \begin{pmatrix}
    e^{2\pi i \delta_1 p_1} R_1 & e^{2\pi i \delta_1 p_2} R_1 & \cdots & e^{2\pi i \delta_1 p_L} R_1 \\[0.4em]
    e^{2\pi i \delta_2 p_1} R_2 & e^{2\pi i \delta_2 p_2} R_2 & \cdots & e^{2\pi i \delta_2 p_L} R_2 \\[0.4em]
                                &                             & \vdots &   \\[0.4em]
    e^{2\pi i \delta_L p_1} R_L & e^{2\pi i \delta_L p_2} R_L & \cdots & e^{2\pi i \delta_L p_L} R_L
  \end{pmatrix}  
  \begin{pmatrix}
    h_1 \\[0.4em]
    h_2 \\[0.4em]
    \vdots\\[0.4em]
    h_L
  \end{pmatrix} \\[0.4em]
  &=\begin{pmatrix}
    R_1 & 0 & \cdots & 0 \\[0.4em]
    0 & R_2 & \cdots & 0 \\[0.4em]
     &      & \vdots &   \\[0.4em]
    0 & 0 & \cdots &  R_L
  \end{pmatrix}  
  \begin{pmatrix}
    e^{2\pi i \delta_1 p_1} &  \cdots & e^{2\pi i \delta_1 p_L}  \\[0.4em]
    e^{2\pi i \delta_2 p_1}  &  \cdots & e^{2\pi i \delta_2 p_L}  \\[0.4em]
                              & \vdots &   \\[0.4em]
    e^{2\pi i \delta_L p_1}  &  \cdots & e^{2\pi i \delta_L p_L}
  \end{pmatrix}  
  \begin{pmatrix}
    h_1 \\[0.4em]
    h_2 \\[0.4em]
    \vdots\\[0.4em]
    h_L
  \end{pmatrix} \\[0.4em]
  &= \diag\big[(R_j)_{j\in J}\big]\,M_J\, \begin{pmatrix}
    h_1 \\[0.4em]
    h_2 \\[0.4em]
    \vdots\\[0.4em]
    h_L
  \end{pmatrix}
  = \begin{pmatrix}
    \boldb^{(1)} \\[0.4em]
    \boldb^{(2)} \\[0.4em]
    \vdots\\[0.4em]
    \boldb^{(L)}
  \end{pmatrix} , 
\end{align*}
where $\boldb^{(j)} = \{b^{(j)}_\lambda\}_{\lambda\in\Lambda_j'} \in \ell_2(\Lambda_j')$. 

If $M_J$ is invertible, then 
the operator $(\widetilde{R}\Phi)^{-1}$ is given in block matrix form by
\[
 (\widetilde{R}\Phi)^{-1}
  = \begin{pmatrix}
    e^{2\pi i \delta_1 p_1} &  \cdots & e^{2\pi i \delta_1 p_L}  \\[0.4em]
    e^{2\pi i \delta_2 p_1}  &  \cdots & e^{2\pi i \delta_2 p_L}  \\[0.4em]
                              & \vdots &   \\[0.4em]
    e^{2\pi i \delta_L p_1}  &  \cdots & e^{2\pi i \delta_L p_L}
  \end{pmatrix}^{-1} 
  \begin{pmatrix}
    R_1^{-1} & 0 & \cdots & 0 \\[0.4em]
    0 & R_2^{-1} & \cdots & 0 \\[0.4em]
     &      & \vdots &   \\[0.4em]
    0 & 0 & \cdots &  R_L^{-1}
  \end{pmatrix}  
\]
Hence $\widetilde{R}\Phi$ is a bounded isomorphism of $\mathcal{H}$ onto $\bigoplus_{j\in J} \ell_2(\Lambda_j')$ and so $\widetilde{R}=(\widetilde{R}\Phi) \Phi^{-1}$ is a bounded isomorphism of $\PW(\Omega_J)$ onto $\bigoplus_{j\in J} \ell_2(\Lambda_j')\simeq\ell_2\big(\bigcup_{j\in J}\Lambda_j'\big)$. 
Therefore, $E\big(\bigcup_{j\in J}\Lambda_j'\big)$ is a Riesz
basis for $L^2(\Omega_J)$ by Proposition~\ref{prop:samp-equivalences}.

On the other hand, if $M_J$ is not invertible, let $w=(w_1,\,\dots,\,w_L)\in\C^L\setminus\{0\}$ satisfy $M_J w = 0$, 
let $h\in \PW(S) \setminus\{0\}$, and consider $(w_1 h,\,\dots,\,w_L h)\in\mathcal{H}$.  Then
\begin{align*}
\widetilde{R}\Phi\begin{pmatrix} w_1 h \\[0.4em] w_2 h \\[0.4em] \vdots \\[0.4em] w_L h \end{pmatrix} 
&= \begin{pmatrix}
    R_1 & 0 & \cdots & 0 \\[0.4em]
    0 & R_2 & \cdots & 0 \\[0.4em]
     &      & \vdots &   \\[0.4em]
    0 & 0 & \cdots &  R_L
  \end{pmatrix}  
  \begin{pmatrix}
    e^{2\pi i \delta_1 p_1} &  \cdots & e^{2\pi i \delta_1 p_L}  \\[0.4em]
    e^{2\pi i \delta_2 p_1}  &  \cdots & e^{2\pi i \delta_2 p_L}  \\[0.4em]
                              & \vdots &   \\[0.4em]
    e^{2\pi i \delta_L p_1}  &  \cdots & e^{2\pi i \delta_L p_L}
  \end{pmatrix}  
  \begin{pmatrix}
    w_1 h \\[0.4em]
    w_2 h \\[0.4em]
    \vdots\\[0.4em]
    w_L h
  \end{pmatrix} \\[0.8em]
  &=\begin{pmatrix}
    R_1h & 0 & \cdots & 0 \\[0.4em]
    0 & R_2h & \cdots & 0 \\[0.4em]
     &      & \vdots &   \\[0.4em]
    0 & 0 & \cdots &  R_Lh
  \end{pmatrix}  
  \begin{pmatrix}
    e^{2\pi i \delta_1 p_1} &  \cdots & e^{2\pi i \delta_1 p_L}  \\[0.4em]
    e^{2\pi i \delta_2 p_1}  &  \cdots & e^{2\pi i \delta_2 p_L}  \\[0.4em]
                              & \vdots &   \\[0.4em]
    e^{2\pi i \delta_L p_1}  &  \cdots & e^{2\pi i \delta_L p_L}
  \end{pmatrix}  
  \begin{pmatrix}
    w_1 \\[0.4em]
    w_2 \\[0.4em]
    \vdots\\[0.4em]
    w_L
  \end{pmatrix}=  \begin{pmatrix}
    0  \\[0.4em]
    0  \\[0.4em]
    \vdots\\[0.4em]
    0 
  \end{pmatrix}.
\end{align*} 
Hence if $f\in \PW(\Omega_J)$ is given by $f = \Phi(w_1h,\,\dots,\,w_Lh) = \sum_{j\in J} w_j e^{2\pi i p_j c (\cdot)} h$, then $f\ne 0$ since $\Phi$ is an isometry, but
\[
\widetilde{R} f = \big(\{f(\lambda)\}_{\lambda\in\Lambda_j'}\big)_{j\in J} = 0 .
\]
Therefore, $\bigcup_{j\in J}\Lambda_j'$ is not a set of uniqueness for $\PW(\Omega_J)$, so that $E\big(\bigcup_{j\in J}\Lambda_j'\big)$ is incomplete in $L^2(\Omega_J)$.

Finding the Riesz bounds amounts to finding lower and upper bounds on the operator $\widetilde{R}$.
Since $\Phi$ is an isometric isomorphism, this is equivalent to finding lower and upper bounds on $\widetilde{R}\Phi$.
By hypothesis, we have 
\[
\alpha_j\,\|f\|^2_{\PW(S)} \le \|R_j f\|^2_{\ell_2(\Lambda_j')} \le \beta_j\,\|f\|^2_{\PW(S)} , 
\quad f\in \PW(S), \;\; 1\le j \le L . 
\]
Hence for $\bh = (h_1,\,\dots,\,h_L)\in\mathcal{H}$, 
\[
\left\| \big[\diag (R_j)\big] \bh \right\|^2_{\oplus_j\ell_2(\Lambda_j')}
  = \left\|(R_j h_j)_{j\in J}\right\|^2_{\oplus_j \ell_2(\Lambda_j')}
  = \sum_{j\in J} \|R_j h_j\|^2_{\ell_2(\Lambda_j')},
\]
and
\[ \left(\min_{j\in J}\alpha_j\right)\sum_{j\in J} \|h_j\|^2_{\PW(S)} \le \sum_{j\in J} \|R_j h_j\|^2_{\ell_2(\Lambda_j')} 
      \le \left(\max_{j\in J}\beta_j\right)\sum_{j\in J} \|h_j\|^2_{\PW(S)}.
\]
Also, we have
\[
\left\| M_J \bh \right\|^2_{\mathcal{H}}
  \le \sigma_{\max}(M_J)^2 \left\| \bh \right\|^2_{\mathcal{H}} = \sigma_{\max}(M_J)^2 \sum_{j\in J} \|h_j\|^2_{\PW(S)}
\]
and
\[
\left\| M_J \bh \right\|^2_{\mathcal{H}} \ge 
  \sigma_{\min}(M_J)^2\left\| \bh \right\|^2_{\mathcal{H}} =
  \sigma_{\min}(M_J)^2 \sum_{j\in J} \|h_j\|^2_{\PW(S)} . 
\]
Since the block matrix representation of $\widetilde{R}\Phi$ is given by 
\[
\widetilde{R}\Phi = \big[\diag (R_j)\big]_{j\in J}\,M_J , 
\]
we obtain
\[
\left(\min_{j\in J}\alpha_j\right)\sigma_{\min}(M_J)^2\left\| \bh \right\|^2_{\mathcal{H}}
\le \|\widetilde{R}\Phi(\bh)\|^2_{\oplus_j \ell_2(\Lambda_j')}
\le \left(\max_{j\in J}\beta_j\right)\sigma_{\max}(M_J)^2\|\bh\|^2_{\mathcal{H}} , 
\]
which yields \eqref{eqn:common-domain-bounds}.
\end{proof}


\subsection{Coincident satellite domains: The coupling
matrix}\label{sec:coincident_satellite}

Assume that all component domains coincide, and apply Proposition~\ref{prop:common-domain} to the $N+1$ components indexed by $0,1,\ldots,N$, with $\delta_0=p_0=0$.
In light of (\ref{eqn:rooted-determinant-identity}), 
all rooted subunions have the Riesz basis property precisely when all principal submatrices of $A$ are nonsingular. This identity
does not impose nonsingularity on phase matrices indexed
only by satellites. The following proposition shows that the same criterion remains valid 
when the satellite domains coincide and the root domain $S_0$ is allowed to be larger.

\begin{proposition}[Equal satellite domains]
\label{prop:equal-satellites}
Let $c>0$, $N\in\N$, and $S_1=\cdots=S_N=T\subset S_0
\subset[0,c]$ be measurable sets of positive measure.
For $j=0,\ldots,N$, let $\Lambda_j\subset c^{-1}\Z$ be a
Riesz spectrum for $S_j$. 
Set $p_0=\delta_0=0$. Let
$p_1,\ldots,p_N$ be distinct nonzero integers, and let
$\delta_1,\ldots,\delta_N\in(0,1)$ be distinct.
Define the coupling matrix $A=\big[1-e^{-2\pi i\delta_jp_k}\big]_{j,k=1}^N$.
For nonempty $K\subset\{1,\ldots,N\}$, put $J=\{0\}\cup K$.
Then
\[
 E\left(\bigcup_{j\in J}(\Lambda_j+\delta_j c^{-1})\right)
 \text{ is a Riesz basis for }
 L^2\left(\bigcup_{j\in J}(S_j+p_jc)\right)
\]
if and only if $A_K=[A_{j,k}]_{j,k\in K}$ is nonsingular.
In particular, all rooted subunions have this property if
and only if every nonempty principal submatrix of $A$ is
nonsingular.
\end{proposition}

\begin{proof}
Set $\Lambda_j'=\Lambda_j+\delta_j c^{-1}$ for $j\in J$, and by relabeling
indices, assume that $K=\{1,\,\dots,\,L\}$.  Let
$\mathcal{H} = \PW(S_0)\oplus\bigoplus_{k\in K}\PW(T)$, and
$\Omega_J=S_0\cup\bigcup_{k\in K}(T+p_kc)$.
As in \eqref{eqn:folding-map} and \eqref{eqn:folding-inverse}, the folding map
\[
\Phi\colon \mathcal{H} \to \PW(\Omega_J);\quad
 (g,\,h_1,\,\dots,\, h_L) \mapsto g+\sum_{k\in K}(1-e^{2\pi i p_k c (\cdot)})h_k
\]
is a bounded isomorphism from $\mathcal{H}$ onto $\PW(\Omega_J)$ by Lemma~\ref{lem:folding-isomorphism}. 
Define for $j\in K$ the sampling maps 
\begin{align*}
  R_0\colon \PW(S_0)\to \ell_2(\Lambda_0); & \quad g\mapsto \{g(\lambda)\}_{\lambda\in\Lambda_0} \\ 
  R_{j,0}\colon \PW(S_0)\to \ell_2(\Lambda_j'); & \quad g\mapsto \{g(\lambda)\}_{\lambda\in\Lambda_j'} \\
  R_j\colon \PW(T)\to \ell_2(\Lambda_j'); & \quad h\mapsto \{h(\lambda)\}_{\lambda\in\Lambda_j'} .
\end{align*}
The operators $R_{j,0}$ are bounded by \eqref{eqn:lattice-bessel}. 
Since $\Lambda_0$ is Riesz spectral for $S_0$ and each $\Lambda_j'$ is Riesz spectral for $T=S_j$ by Lemma~\ref{lem:RB-basic-operations}, the operators $R_0$ and $R_j$ are bounded isomorphisms by Proposition~\ref{prop:samp-equivalences}. 
Finally, define the sampling map $\widetilde{R} \colon \PW(\Omega_J) \to \ell_2(\Lambda_0) \oplus \bigoplus_{j\in K} \ell_2(\Lambda_j')$ by
\[
f \mapsto (R_0 f,\, R_1 f,\,\dots,\, R_L f) = \big(\{f(\lambda)\}_{\lambda\in\Lambda_0},\, \{f(\lambda)\}_{\lambda\in\Lambda_1'},\,\dots,\, \{f(\lambda)\}_{\lambda\in\Lambda_L'}\big) . 
\]
Then as in (\ref{eqn:block-matrix-rep}) we have the representation
\[
 \widetilde{R}\Phi(g,\,h_1,\,\dots,\, h_L) = 
 \begin{pmatrix}
 R_0 & 0  & \cdots & 0 \\[0.4em]
 R_{1,0} & \overline{A_{1,1}} R_1 & \cdots & \overline{A_{1,L}} R_1 \\[0.4em]
 \vdots & \vdots & \ddots & \vdots \\[0.4em]
 R_{L,0} & \overline{A_{L,1}} R_L & \cdots & \overline{A_{L,L}} R_L 
\end{pmatrix}
\begin{pmatrix}
 g \\[0.4em]
 h_1 \\[0.4em]
 \vdots \\[0.4em]
 h_L
\end{pmatrix}
  = \begin{pmatrix}
    \boldb^{(0)} \\[0.4em]
    \boldb^{(1)} \\[0.4em]
    \vdots\\[0.4em]
    \boldb^{(L)}
  \end{pmatrix} 
\]
where $\boldb^{(0)} \in \ell_2(\Lambda_0)$ and $\boldb^{(j)} \in \ell_2(\Lambda_j')$, $j\in K$,
denote the sequences of samples of $\Phi(g,\,h_1,\,\dots,\, h_L)$ on $\Lambda_0$ and on
$\Lambda_j'$, respectively.

Assume that $A_K$ is nonsingular, and let $\boldb^{(0)} \in\ell_2(\Lambda_0)$ and $\boldb^{(j)} \in\ell_2(\Lambda_j')$, $j\in K$, be arbitrary.
We will show that the equation above has a unique solution $(g,\,h_1,\,\dots,\, h_L)\in\mathcal{H}$.
The first row gives $g = R_0^{-1} \boldb^{(0)}$, and the $h_j$ must satisfy
\[
 \begin{pmatrix}
\overline{A_{1,1}} R_1 & \cdots & \overline{A_{1,L}} R_1 \\[0.4em]
 \vdots & \ddots & \vdots \\[0.4em]
 \overline{A_{L,1}} R_L & \cdots & \overline{A_{L,L}} R_L
\end{pmatrix}
\begin{pmatrix}
 h_1 \\[0.4em]
 \vdots \\[0.4em]
h_L
\end{pmatrix}
= \begin{pmatrix}
 \boldb^{(1)} - R_{1,0} g \\[0.4em]
 \vdots \\[0.4em]
 \boldb^{(L)} - R_{L,0} g \\[0.4em]
\end{pmatrix}, 
\]
that is, 
\[
\big(\big[\diag(R_j)\big]_{j\in K}\, \overline{A_K}\big) \bh = \big(\boldb^{(j)} - R_{j,0}
g\big)_{j\in K} . 
\]
Since $\overline{A_K}$ and $R_j$ are invertible, we have the unique solution 
\[
\bh = \overline{A_K}^{\,-1} \big[\diag R_j^{-1}\big] \big(\boldb^{(j)} - R_{j,0} g\big)_{j\in K} . 
\]
This shows that $\widetilde{R}\Phi$ is a bijection, and moreover, the above formulas imply that $\widetilde{R}\Phi$ is a bounded isomorphism. 
Therefore, $\widetilde{R}=(\widetilde{R}\Phi)\Phi^{-1}$ is a bounded isomorphism from $\PW(\Omega_J)$
onto $\ell_2(\Lambda_0) \oplus \bigoplus_{j\in K} \ell_2(\Lambda_j')$. 
Consequently, the union is a Riesz basis by Proposition~\ref{prop:samp-equivalences}.

Now, suppose that $A_K$ is singular. Then $\overline{A_K}$ is also singular. Choose $\bw = (w_1,\,\dots,\,w_L)\in \C^L\setminus\{0\}$ so that $\overline{A_K}\, \bw = 0$, and $0\ne h\in\PW(T)$. Then $(0,\,\bh) = (0,\, w_1 h,\,\dots,\, w_L h)\in\mathcal{H}$ is nonzero and
\begin{align*}
\widetilde{R}\Phi(0,\,\bh) &= 
 \begin{pmatrix}
 R_0 & 0  & \cdots & 0 \\[0.4em]
 R_{1,0} & \overline{A_{1,1}} R_1 & \cdots & \overline{A_{1,L}} R_1 \\[0.4em]
 \vdots & \vdots & \ddots & \vdots \\[0.4em]
 R_{L,0} & \overline{A_{L,1}} R_L & \cdots & \overline{A_{L,L}} R_L 
\end{pmatrix}
\begin{pmatrix}
 0 \\[0.4em]
 w_1 h \\[0.4em]
 \vdots \\[0.4em]
 w_L h
\end{pmatrix} \\[0.4em]
&= \begin{pmatrix}
   0  \\[0.4em]
    \begin{pmatrix} \overline{A_{1,1}} R_1 h & \cdots & \overline{A_{1,L}} R_1 h \\[0.4em]
                    \vdots  & \ddots & \vdots \\[0.4em]
                    \overline{A_{L,1}} R_L h & \cdots & \overline{A_{L,L}} R_L h 
    \end{pmatrix} 
    \begin{pmatrix} 
         w_1 \\[0.4em]
        \vdots \\[0.4em]
        w_L
    \end{pmatrix}
\end{pmatrix} \\[0.4em]
&= \begin{pmatrix}
 0  \\[0.4em]
\big[\diag(R_j h)\big]_{j\in K}\, \overline{A_K}\, \bw \\[0.4em]
\end{pmatrix}
= \begin{pmatrix}
    0 \\[0.4em]
    0 \\[0.4em]
    \vdots\\[0.4em]
    0
  \end{pmatrix} . 
\end{align*}
Therefore, with $f = \Phi(0,\,\bh) = \sum_{k\in K}(1-e^{2\pi i p_k c (\cdot)}) w_k h$, we have $f\ne 0$ since $\Phi$ is injective, but $\widetilde{R} f = 0$. Consequently,  $\bigcup_{j\in J}\Lambda_j'$ is not a set of uniqueness for $\PW(\Omega_J)$, equivalently, $E\big(\bigcup_{j\in J}\Lambda_j'\big)$ is incomplete in $L^2(\Omega_J)$.
\end{proof}

\subsection{Generic invertibility of the coupling and phase matrices}
\label{sec:generic-invertibility}

Note that by Proposition~\ref{prop:common-domain}, the \emph{full hierarchy} 
(the Riesz basis property for every subunion of a common domain)
is achieved precisely when all principal minors of the phase matrix are nonzero, 
and by Proposition~\ref{prop:equal-satellites}, the \emph{rooted hierarchy}
(the Riesz basis property for every rooted subunion, when all satellite domains are equal) 
is achieved precisely when all principal minors of the coupling matrix are nonzero.
It turns out that both properties hold generically.

\begin{proposition}[Generic nonvanishing of principal minors]
\label{prop:generic-minors} 
Let $N\in\N$. 
\begin{itemize}
\item[{\rm (a)}]  For almost every 
$\delta=(\delta_1,\ldots,\delta_N)\in\R^N$ with respect to Lebesgue measure, 
every principal submatrix of
the coupling matrix
\begin{equation}\label{eqn:coupling2}
 A(\delta)=\big[1-e^{-2\pi i \delta_j p_k}\big]_{j,k=1}^N
\end{equation}
is nonsingular for every choice of distinct nonzero integers $p_1,\ldots,p_N$.

\item[{\rm (b)}]  For almost every 
$\delta=(\delta_1,\ldots,\delta_N)\in\R^N$ with respect to Lebesgue measure, and letting $\delta_0=p_0=0$,
every principal submatrix of the phase matrix
\[
 M_{\{0,1,\dots,N\}}
    = \begin{pmatrix}
        1 & 1 & 1 & \cdots & 1 \\ 
        1 & e^{2\pi i \delta_1 p_1} & e^{2\pi i \delta_1 p_2} & \cdots & e^{2\pi i \delta_1 p_N} \\[0.4em]
        1 & e^{2\pi i \delta_2 p_1} & e^{2\pi i \delta_2 p_2} & \cdots & e^{2\pi i \delta_2 p_N} \\[0.4em]
          &                                 &  \vdots                         &                  \\[0.4em]
        1 & e^{2\pi i \delta_N p_1} & e^{2\pi i \delta_N p_2} & \cdots & e^{2\pi i \delta_N p_N} 
    \end{pmatrix}               
\]
that contains the first row and column is nonsingular 
for every choice of distinct nonzero integers $p_1,\ldots,p_N$.

\item[{\rm (c)}]
For almost every 
$\delta=(\delta_1,\ldots,\delta_N)\in\R^N$ with respect to Lebesgue measure, every principal submatrix of
the phase matrix
\[
M_{\{1,\dots,N\}} = \big[e^{2\pi i \delta_j p_k}\big]_{j,k=1}^N
= \begin{pmatrix}
        e^{2\pi i \delta_1 p_1} & e^{2\pi i \delta_1 p_2} & \cdots & e^{2\pi i \delta_1 p_N} \\[0.4em]
        e^{2\pi i \delta_2 p_1} & e^{2\pi i \delta_2 p_2} & \cdots & e^{2\pi i \delta_2 p_N} \\[0.4em]
              \vdots            &     \vdots              &        &    \vdots               \\[0.4em]
        e^{2\pi i \delta_N p_1} & e^{2\pi i \delta_N p_2} & \cdots & e^{2\pi i \delta_N p_N} 
  \end{pmatrix}               
\]
is nonsingular for every choice of distinct integers $p_1,\ldots,p_N$.
\end{itemize} 
\end{proposition}

\begin{proof}
(a).  We will first prove something stronger than what is required, namely that for every
choice of distinct nonzero real numbers $p_1,\ldots,p_N$, for almost every 
$\delta=(\delta_1,\ldots,\delta_N)\in\R^N$ with respect to Lebesgue measure, 
every square submatrix of the coupling matrix \eqref{eqn:coupling2} is nonsingular.
To that end let $p_1,\ldots,p_N$ be given, and fix nonempty index sets 
$I,K\subset\{1,\ldots,N\}$ with $|I|=|K|=m$ and consider the functions
\[
 F_k(t)=1-e^{-2\pi i p_k t},\quad k\in K.
\]
On every nonempty open interval, the functions $F_k$ are linearly independent, viz.,
if 
\[
0 = \sum_{k\in K} c_k\,F_k(t) = \sum_{k\in K} c_k\,(1-e^{-2\pi i p_k t}) 
    = \bigg(\sum_{k\in K} c_k\bigg) - \sum_{k\in K} c_k\,e^{-2\pi i p_k t}
\]
then by the linear independence of the exponentials with distinct frequencies $0$ and $p_k$, $k\in K$,
$c_k = 0$ for $k\in K$.  
Consequently, the vectors $\big(F_k(t)\big)_{k\in K}\in\C^m$, $t\in\R$, span $\C^m$; otherwise, some nonzero
$(c_k)_{k\in K}$ would satisfy $\sum_{k\in K}c_k\,F_k(t)=0$ for all $t$. So, there exist $m$ values of $t$ for which these vectors are linearly independent, that is, the matrix $\big[F_k(\delta_j)\big]_{j\in I,k\in K}$ is invertible for a suitable choice of the numbers $\delta_j$, $j\in I$. It follows
that the mapping
\[
D_{I,K} \colon \R^N \to \C;\quad
\bdel = (\delta_1,\ldots,\delta_N) \mapsto \det[F_k(\delta_j)]_{j\in I,k\in K} , \]
which depends only on the coordinates $\delta_j$, $j\in I$,
is not identically zero. Since $|D_{I,K}|^2$ is a real analytic real-valued function defined on $\R^N$,
its zero set has measure zero. Taking the union over the finitely many pairs $(I,K)$ proves the assertion.

In particular, for fixed distinct nonzero integers $p_1,\,\dots,\, p_N$, the set of all
$\bdel\in\R^N$ for which some principal submatrix of $A(\bdel)$ is singular has measure zero.
Since there are only countably many choices of distinct nonzero integers $p_1,\,\dots,\, p_N$,
the union of these sets over all such choices also has measure zero. This proves {\rm
(a)}.

\smallskip\noindent (b).
This follows immediately from part (a) by Lemma~\ref{lem:coupling-phase-matrix}.

\smallskip\noindent (c).
Multiplying the $j$-th row of $M_{\{1,\dots,N\}}$ by $e^{-2\pi i \delta_j p_1}$, then the $k$-th column by 
$e^{-2\pi i \delta_1 (p_k - p_1)}$ we arrive at the matrix
\[
%
\begin{pmatrix}
    1  & 1                                                            & \cdots & 1    \\[0.4em]
    1  & e^{2\pi i (\delta_2 - \delta_1) (p_2 - p_1)} & \cdots & e^{2\pi i (\delta_2 - \delta_1) (p_N - p_1)}  \\[0.4em]
       &                                                              & \vdots &                               \\[0.4em]
    1  & e^{2\pi i (\delta_N - \delta_1) (p_2 - p_1)} & \cdots & e^{2\pi i (\delta_N - \delta_1) (p_N - p_1)}
\end{pmatrix} . 
\]
By \eqref{eqn:rooted-determinant-identity}, 
the invertibility of the above matrix is equivalent to the invertibility of the corresponding $(N-1)\,\times\,(N-1)$ shifted coupling matrix
\begin{equation}\label{eqn:shifted-coupling-matrix}
A'(\delta_1,\,\delta_2,\,\dots,\,\delta_N) = \begin{pmatrix}
    1 - e^{-2\pi i (\delta_2 - \delta_1) (p_2 - p_1)} & \cdots & 1 - e^{-2\pi i (\delta_2 - \delta_1) (p_N - p_1)}  \\[0.4em]
                  \vdots                                               &  \ddots     &              \vdots                           \\[0.4em]
    1 - e^{-2\pi i (\delta_N - \delta_1) (p_2 - p_1)} & \cdots & 1 - e^{-2\pi i (\delta_N - \delta_1) (p_N - p_1)}
\end{pmatrix}.
\end{equation}
Now suppose that $\bdel = (\delta_1,\,\delta_2,\,\dots,\,\delta_N)\in\R^N$ is in the exceptional set for $M_{\{1,\dots,N\}}$, that is,
for some nonempty subset $J\subseteq \{1,\,\dots,\,N\}$, $M_J = \big[e^{2\pi i \delta_j
p_k}\big]_{j,k\in J}$
is singular for some choice of distinct integers $p_k$. Then clearly, $|J|\ge2$. Fix $j_0\in J$, and carry out the above normalization
with the index $j_0$ in place of $1$. 
By multiplying the $j$-th row of $M_J$ by $e^{-2\pi i \delta_j p_{j_0}}$, then the $k$-th column by
$e^{-2\pi i \delta_{j_0} (p_k - p_{j_0})}$, we arrive at the matrix $\big[e^{2\pi i
(\delta_j-\delta_{j_0}) (p_k - p_{j_0})}\big]_{j,k\in J}$, whose row and column with index $j_0$ consist of ones.
By \eqref{eqn:rooted-determinant-identity}, which holds for arbitrary real parameters, the coupling matrix
\[
\big[1 - e^{-2\pi i (\delta_j - \delta_{j_0}) (p_k - p_{j_0})}\big]_{j,k\in
J\setminus\{j_0\}}
\]
is singular. It is a principal submatrix of the $(N-1)\,\times\, (N-1)$ coupling matrix \eqref{eqn:coupling2} with the shifts
$\delta_j-\delta_{j_0}$ and the distinct nonzero integers $p_k-p_{j_0}$, where $j,k\ne j_0$.
Therefore, $(\delta_j-\delta_{j_0})_{j\ne j_0}\in\R^{N-1}$ is in the exceptional set
of the $(N-1)\,\times\, (N-1)$ coupling matrix \eqref{eqn:coupling2}, which has measure
zero in $\R^{N-1}$ by part (a).
Calling this set $E$, we have shown that $\bdel$ belongs to one of the $N$ sets \[
E_{j_0} = \big\{\bdel\in\R^N \colon (\delta_j-\delta_{j_0})_{j\ne j_0}\in E\big\},\quad 1\le j_0\le N .
\]
Each set $E_{j_0}$ is the image of $\R\times E$ under an invertible linear map, so it has measure zero in $\R^N$. 
Therefore, the exceptional set for $M_{\{1,\dots,N\}}$ has measure zero, and the
result follows. 
\end{proof}

As a consequence of Proposition~\ref{prop:generic-minors}, 
we have the following generic versions of Propositions~\ref{prop:common-domain} and \ref{prop:equal-satellites}
when $S_1=\cdots=S_N$.

\begin{corollary}
\label{cor:generic-satellites}
Let $c>0$, $N\in\N$, and $\delta_0=p_0=0$. Let $S_1=\cdots=S_N=T\subset S_0\subset[0,c]$ be measurable sets with 
positive measure, and let $\Lambda_n\subset c^{-1}\Z$ be Riesz spectral for $S_n$, $n=0,\ldots,N$. 
Then, for almost every $(\delta_1,\ldots,\delta_N)\in(0,1)^N$,
\[
 E\bigg(\bigcup_{n\in J}(\Lambda_n+\delta_n c^{-1})\bigg)
 \text{ is a Riesz basis for }
 L^2\bigg(\bigcup_{n\in J}(S_n+p_nc)\bigg)
\]
for every $J\subset\{0,\ldots,N\}$ containing $0$ and every choice of distinct nonzero integers $p_1,\ldots,p_N$.
\end{corollary}

\begin{proof}
By Proposition~\ref{prop:generic-minors}(a), outside a Lebesgue null set every principal submatrix of $A(\delta)$  
is nonsingular for all distinct nonzero integers $p_1,\,\dots,\,p_N$.
For such $\delta = (\delta_1,\ldots,\delta_N)$, the shifts $\delta_1,\ldots,\delta_N$ are distinct, since equal shifts give equal rows of $A(\delta)$ and thus a singular $2\times2$ principal
submatrix.
Therefore, Proposition~\ref{prop:equal-satellites} gives the conclusion for every rooted subunion.
\end{proof}

When $S_0$ also coincides with the other domains, we obtain the generic full-hierarchy property for all 
nonempty subunions.

\begin{corollary}[Generic full hierarchy on a common domain]\label{cor:common-domain-hierarchy}
Let $c>0$ and $N\in\N$. Let $S\subset[0,c]$ be a measurable set with positive measure, and let 
$\Lambda_1,\ldots,\Lambda_N\subset c^{-1}\Z$ be Riesz spectral for $S$. 
For almost every $(\delta_1,\ldots,\delta_N)\in(0,1)^N$, for every collection of distinct
integers $p_1,\ldots,p_N$, and every nonempty set $J\subset\{1,\ldots,N\}$, 
\[
 E\bigg(\bigcup_{n\in J}(\Lambda_n+\delta_n c^{-1})\bigg)
 \text{ is a Riesz basis for }
 L^2\bigg(\bigcup_{n\in J}(S+p_nc)\bigg).
\]
\end{corollary}

\begin{proof}
By Proposition~\ref{prop:generic-minors}(c), outside a Lebesgue null set every principal submatrix of $M_{\{1,\dots,N\}}$  
is nonsingular for all distinct integers $p_1,\,\dots,\,p_N$. 
For such $\delta = (\delta_1,\ldots,\delta_N)$, the shifts are distinct, since equal shifts give equal rows of $M_{\{1,\dots,N\}}$. 
Therefore, Proposition~\ref{prop:common-domain} gives the conclusion.
\end{proof}

Under the assumptions of Corollary~\ref{cor:generic-satellites}, the Riesz basis
property also holds for every nonempty subunion, rooted or not, for almost every shift
vector.
Indeed, Corollary~\ref{cor:generic-satellites} treats all rooted subunions, while Corollary~\ref{cor:common-domain-hierarchy} applied to $T$ treats all nonempty subunions without the root domain $S_0$. 

\begin{remark}
\label{rem:prime-shifts}
\noindent (a). Let the domains, spectra, and distinct integer translations $p_1,\ldots,p_N$ be as in Corollary~\ref{cor:common-domain-hierarchy}. Choose a prime
\[
 q>\max\left\{N,\max_{1\leq j,k\leq N}|p_j-p_k|\right\}
 \quad\text{and set}\quad \delta_j=j/q
\quad \text{for} \;\; 1\leq j\leq N .
\]
For every nonempty $J\subset\{1,\ldots,N\}$, the phase matrix $M_J=[e^{2\pi ijp_k/q}]_{j,k\in J}$ is a square submatrix of the unnormalized $q\times q$ Fourier matrix: the residues $p_k\bmod q$ are distinct, as are the row indices $j$.
Chebotar\"ev's theorem on roots of unity asserts that every such submatrix is nonsingular (see \cite[pp.\,274--277]{Os1926}, \cite[Lemma~1.3]{Tao05}, and \cite{SL96}).
Therefore, Proposition~\ref{prop:common-domain} gives the full hierarchy
for these explicit shifts.
The prime construction underlying
\cite[Proposition~14(b)]{Le22-unions} already gives explicit
full hierarchies for equal domains in the setting recalled
in Proposition~\ref{prop:combineRB-multiple-sets}. The present
observation applies the same Fourier-minor mechanism to
arbitrary prescribed distinct integer translations.



\smallskip\noindent (b).  We point out that the full-hierarchy conclusion need not hold for a prescribed triangular choice of parameters. In Example~\ref{ex:root-condition-essential}, the coupling matrix $A$ is triangular and invertible, but the phase matrix $M_{\{1,2\}}$ is singular. Therefore, the rooted subunion property alone does not imply the Riesz basis property for subunions that omit the root.
\end{remark}






\section{Comparison with Related Work}
\label{sec:ComparisonRelatedWork}

\subsection{Riesz bases for unions of intervals}
\label{subsec:RBintervals}


As mentioned in Section~\ref{sec:intro}, Kozma and Nitzan \cite{KN15} proved that for any finite union $S$ of disjoint intervals in $[0,1)$, there exists a Riesz spectrum $\Lambda \subset \Z$ for $S$. 
Their proof relies on the following lemma.

\begin{lemma}[{\cite[Lemma~2]{KN15}}]
\label{lem:KN15-Lemma2}
Let $N \in \N$ and let $S \subset [0,1)$ be a measurable set.
For $n = 1, \ldots, N$, define
\[
\begin{split}
A_{\geq n}
:=& \Big\{ t \in [0, \tfrac{1}{N}) : t+ \tfrac{k}{N} \in S \;\; \text{for at least $n$ values of} \;\; k \in \{ 0 , 1, \ldots, N{-}1 \} \Big\} \\
=& \left\{ t \in [0, \tfrac{1}{N}) :
       {\textstyle \sum_{k=0}^{N-1}\chi_S(t+k/N)\geq n } \right\} . 
\end{split}
\]
If $\Lambda_n \subset N\Z$ is a Riesz spectrum for $A_{\geq n}$, $n=1,\ldots,N$, respectively,
then $\bigcup_{n=1}^N (\Lambda_n {+} n)$ is a Riesz spectrum for $S$. 
\end{lemma}

Note that the sets $A_{\geq 1} \supset \cdots \supset A_{\geq N}$ are
nested and depend on the geometry of the entire set $S$.
However, these sets need not be translates of its prescribed components.
For example, let $N=3$,
$S_1=[0,\frac{2}{9})$, $S_2=[\frac{4}{9},\frac{2}{3})$, and $S=S_1\cup S_2$.
Then $A_{\geq1}=[0,\frac{1}{3})$,
$A_{\geq2}=[\frac{1}{9},\frac{2}{9})$, and $A_{\geq3}=\emptyset$, 
so neither nonempty layer is a translate of $S_1$ or of $S_2$.
Therefore, Lemma~\ref{lem:KN15-Lemma2} does not directly combine
arbitrary prescribed Riesz spectra for $S_1$ and $S_2$. 
For nested domains, Lemma~\ref{lem:KN15-Lemma2} provides a construction of hierarchical exponential Riesz bases. We recall the relevant result for comparison.

\begin{proposition}[{\cite[Proposition~14]{Le22-unions}}]
\label{prop:combineRB-multiple-sets}
Let $M,N \in \N$ with $M \leq N$, and let $S_M  \subset \cdots \subset S_1 \subset [0,\frac{1}{N})$ be measurable sets.
Assume that $\Lambda_m \subset N \Z$ is a Riesz spectrum for $S_{m}$, $m = 1,\ldots,M$, respectively. \\ 
(a) For any permutation $\{ \ell_n \}_{n=1}^N$ of $\{ 1, \ldots, N \}$,
\[
\text{
$E \left(\bigcup_{m=1}^M (\Lambda_{m} {+} m ) \right)$ is a Riesz basis for $L^2 \left(\bigcup_{m=1}^M (S_{m} {+} \tfrac{\ell_m {-} 1}{N} ) \right)$.
}
\]
(b) If $N$ is prime, then for any permutations $\{ k_n \}_{n=1}^N$ and $\{ \ell_n \}_{n=1}^N$ of $\{ 1, \ldots, N \}$,
and any nonempty $J \subset \{ 1,\ldots,M\}$,
\[
\text{
$E \left(\bigcup_{m \in J} (\Lambda_{m} {+} k_m ) \right)$ is a Riesz basis for $L^2 \left(\bigcup_{m \in J} (S_{m} {+} \tfrac{\ell_m {-} 1}{N} ) \right)$.
}
\]
\end{proposition}

Proposition~\ref{prop:combineRB-multiple-sets} requires the domains to be nested, i.e., $S_M  \subset \cdots \subset S_1 \subset [0,\frac{1}{N})$, but their translated union 
$\cup_{m \in J} (S_{m} {+} \tfrac{\ell_m {-} 1}{N} )$ always lies in $[0,1)$, 
and when $N$ is prime the Riesz basis property holds for every nonempty subunion.
(In Proposition~\ref{prop:combineRB-multiple-sets}, $M$ is the number of domains and $[0,1)$ is divided into $N$ intervals of length $1/N$; in Theorem~\ref{thm:combineTwoRB-general-multiple-sets}, $N$ is the number of satellite domains.) 
On the other hand, Theorem~\ref{thm:combineTwoRB-general-multiple-sets} requires only $S_1, S_2, \ldots, S_N \subset S_0 \subset [0,c]$, allowing for arbitrary prescribed lattice spectra on those domains, 
but gives only the rooted subunion property, with a restriction on the parameters $\delta_n$ and $p_n$ (see Remark~\ref{rem:triangular-spread}).

\subsection{Sampling on incommensurable lattices}
\label{subsec:SamplingTheory}

%

In \cite{W96-JFAA}, the author investigates the problem of sampling on unions of incommensurable lattices, and 
proves the following theorem.

\begin{theorem}[{\cite[Theorems~3.1 and 5.1]{W96-JFAA}}]
\label{thm:W96-JFAA-thm3.3}
Given $0<r_1\,<\,r_2\,<\,\cdots\,<\, r_m$ where $r_i/r_j$ is irrational if $i\ne j$, 
the system
\begin{equation}\label{eqn:W96-JFAA-thm3.3}
E\bigg(\bigcup_{j=1}^m \frac{1}{r_j}\Z\bigg)\cup\big\{t,\,t^2,\,\dots,\,t^{m-1}\big\} \
\text{is complete in}\ L^2 \big[ 0, \textstyle \sum_{i=1}^m {r_i} \big] .
\end{equation}
\end{theorem}

In \cite[Section~4]{W96-JFAA}, the result is generalized to unions of incommensurable rectangular lattices
in higher dimensions.
The system of \eqref{eqn:W96-JFAA-thm3.3} is in fact minimal, that is, it ceases
to be complete if any one of its elements is removed; in particular, none of the functions
$t,\,t^2,\,\dots,\,t^{m-1}$ can be omitted.\footnote{Here, the functions $t,\,t^2,\,\dots,\,t^{m-1}$ account for the point $0$, which lies in every $\frac{1}{r_j}\Z$ for $j = 1, \ldots, m$, but appears only once in their union.}
However, the functions $t,\,t^2,\,\dots,\,t^{m-1}$ can be replaced by exponentials:
for any distinct points $\omega_1,\,\dots,\,\omega_{m-1} \in \R \setminus \bigcup_{j=1}^m \frac{1}{r_j}\Z$, the system
$E\big(\bigcup_{j=1}^m \frac{1}{r_j}\Z \cup \{\omega_1,\,\dots,\,\omega_{m-1}\}\big)$ is complete and minimal in $L^2 \big[ 0, \sum_{i=1}^m {r_i} \big]$ \cite[Lemma~4.1]{GHW00}.
For $m\ge 2$, the system of \eqref{eqn:W96-JFAA-thm3.3} is a Bessel sequence but not a frame, and hence not a Riesz basis, for
$L^2 \big[ 0, \textstyle \sum_{i=1}^m {r_i} \big]$ \cite[Theorems~5.2 and~5.3]{W96-JFAA}.

The proof given in \cite{W96-JFAA} is elementary and uses a decomposition similar to 
\eqref{eqn:folding-map} and \eqref{eqn:folding-inverse}. 
By Lemma~\ref{lem:folding-isomorphism} with $N=1$, $c=r_2$, $p_1=1$, $S_0=[0,r_2]$ and $S_1=[0,r_1]$, 
every $f\in \PW([0,r_1+r_2])$ can be written as
\begin{equation}\label{eqn:origdecomp}
f(x) = g(x) + (1 - e^{2\pi i r_2 x}) h(x) , 
\end{equation}
where $g\in \PW([0,r_2])$ and $h\in \PW([0,r_1])$. 
If $f$ vanishes on $\frac{1}{r_2}\Z$, then so does $g$, so that $g=0$ and hence $f = (1-e^{2\pi i r_2 x}) h$, which is \cite[Lemma~3.1]{W96-JFAA} up to a normalization. 

It should be noted that while (\ref{eqn:origdecomp}) gives an elementary proof of Theorem~\ref{thm:W96-JFAA-thm3.3},
the result also follows from well-known complex-variable techniques going back to Paley
and Wiener, Levinson \cite{PW34, L40}, and to Levin in the 1960s,
in particular the theory of functions of sine-type (see \cite{L61}, \cite[Lectures~22--23]{L96}).
Completeness results like Theorem~\ref{thm:W96-JFAA-thm3.3} have been applied to problems in integral geometry, 
for example, local Pompeiu problems 
(see e.g., \cite{BY89, BY91, BGY90a}),
the local Three Squares Theorem 
(see e.g., \cite{BGY90b, W05, GHW00, S00, W26}), 
and to deconvolution problems with applications to signal and image processing (see e.g., \cite{BP90,  W94, W98, CW01, EW03, C23}).

There are also higher dimensional versions of decomposition results like \eqref{eqn:origdecomp}, in which a function whose Fourier
transform is supported on a convex symmetric polygon in $\R^2$, or on a zonotope in $\R^d$, 
is expressed through a function bandlimited to a set of simpler structure (a fundamental parallelogram of a lattice in the case of a polygon) and a function bandlimited to a smaller polygon or zonotope.
For example, let $M$ be the $2N$-sided symmetric polygon in $\R^2$
generated by the vectors $b_1,\,\dots,\,b_N\in\R^2$, that is,
\[
M = \bigg\{\sum_{n=1}^N t_n\,b_n \colon t_n\in[-\tfrac12, \tfrac12]\bigg\},
\]
where the vectors $b_n$ are ordered and oriented so that $b_1, \dots, b_N$ are the vectors along $N$ consecutive sides of $M$, taken in counter-clockwise order.
In \cite[Lemma~3.1]{W17}, 
it is shown that every $f\in \PW(M)$ can be written as
\begin{equation}\label{eqn:decomp-poly}
f(x) = g(x) + \sin\big(\pi \ip{x}{b_N}\big)\,h(x)
\end{equation}
where $g\in \PW(M_0)$ and $M_0$ is the parallelogram generated by the vectors
$\sum_{n=1}^{N-1} b_n$ and
$b_N$, and $h\in \PW(M')$ where $M'$ is the $(2N-2)$-sided symmetric polygon given by 
\[
M' = \bigg\{\sum_{n=1}^{N-1} t_n\,b_n \colon t_n\in[-\tfrac12, \tfrac12]\bigg\}.
\]
Since $\sin(\pi t)=\tfrac{i}{2}\,e^{-\pi i t}\,(1-e^{2\pi i t})$, this is a decomposition like \eqref{eqn:origdecomp}, with $h$ replaced by a modulation of $h$.
It is used in \cite{W17} to derive unions of at most $N-1$ shifted lattices that are sets of uniqueness for $\PW(M)$, so that the corresponding exponentials are complete in $L^2(M)$ (see also \cite{LR00}). 
A further generalization of this construction to zonotopes in $\R^d$ is given in \cite{DL19}. 
There, $\Omega_N$ is the zonotope in $\R^d$ generated by the vectors $u_1,\,\dots,\,u_N\in\R^d$, that is,
\[
\Omega_N = \bigg\{\sum_{n=1}^N t_n\,u_n \colon  t_n\in[-\tfrac12, \tfrac12]\bigg\} , 
\]
and every $f\in \PW(\Omega_N)$ has a decomposition of the form \eqref{eqn:decomp-poly}, 
with $u_N$ in place of $b_N$, where $h\in \PW(\Omega_{N-1})$ and $g\in \PW(\Sigma_N)$, provided that $u_1,\,\dots,\,u_{N-1}$ span $\R^d$ and, after a linear change of variables, $u_N=(0,\ldots,0,1)$.
Here, $\Sigma_N=\{(\omega,s)\in\Pi_N\times\R \colon |s-\varphi(\omega)|\le\tfrac12\}$ is a \emph{cylindric set} over a zonotope $\Pi_N$ in $\R^{d-1}$, with a bounded measurable function $\varphi$ on $\Pi_N$. 
This decomposition is used in \cite{DL19} to construct Riesz bases of exponentials 
for all zonotopes in $\R^d$, that is, for all convex centrally symmetric polytopes in
$\R^d$ whose faces of all dimensions are centrally symmetric. Here, the frequency sets are unions of perturbed lattices in $\R^d$, rather than unions of shifted lattices as in \cite{W17}.

Decomposition formulas like \eqref{eqn:origdecomp} have also been established in the setting of 
locally compact abelian groups (\cite{BF01-JFAA, BFW06}), viz.

\begin{theorem}\label{thm:BFW06-typical1}
{\rm (cf.~Theorem~3.2 in \cite{BFW06})}
Let $G$ be a locally compact abelian group, $H$ a lattice in $G$, $R\subset\widehat G$ a fundamental domain of $H^\perp$, and $\eta\in H^\perp \setminus \{0\}$.  
Let $N\in\N$ be such that $0,\eta,\ldots,(N-1)\eta$ are distinct. Assume that $K\subset\widehat G$ can be written as
$K=K_0 \cup K_1$ with measurable sets $K_0\subseteq R$, $K_1-\eta\subseteq K$, and $K_1\subseteq \bigcup_{j=1}^{N-1} (j\eta + R)$. Assume that $f\in L^2(G)$ is continuous and that $\widehat{f}$ vanishes
outside of $K$.  Then
\[f(x) = f_0(x) + \big(1 - e^{-2\pi i\ip{x}{\eta}}\big)\,f_1(x)\]
where $f_0,f_1\in L^2(G)$ are continuous and $\widehat{f}_i$ vanishes outside $K_i$, $i=0,\,1$, respectively.
\end{theorem}


From this, the authors derived sampling theorems analogous to Theorem~\ref{thm:W96-JFAA-thm3.3} on unions of shifted lattices in $G$, viz.
\begin{theorem}\label{thm:BFW06-typical2}
{\rm (cf.~Theorem~4.3 in \cite{BFW06})}
Let $K$, $K_0$, and $K_1$ be as above, and assume that $X \subseteq G$ has the property that
continuous functions $h\in L^2(G)$ whose Fourier transforms vanish outside of $K_1$ can be reconstructed
from the samples $h(z)$, $z\in X$.  If $x_0\in G$ satisfies
\[e^{-2\pi i\ip{z-x_0}{\eta}} \ne 1 \ \mbox{for all}\ z\in X,\]
then any continuous $f\in L^2(G)$ with Fourier transform vanishing outside $K$ can be reconstructed
from its samples $f(z)$, $z\in X \cup (x_0 + H)$.
\end{theorem}

The more general setting of these results
allows for the establishment of sampling theorems both in the discrete setting of $\Z^d_p = (\Z/p\Z)^d$ which is valuable for
applications, and in higher-dimensional settings. 
In addition, the authors of \cite{BF01-JFAA,BFW06} examine some issues of
stability for these reconstruction formulas and algorithms for sampling on unions of shifted lattices, and numerical stability is discussed in \cite{BF01-JFAA}.




\section{Conclusion and Future Directions}
\label{sec:conclusion}

We have presented a simultaneous coupling-matrix formulation
and a direct folding proof for combining prescribed
exponential Riesz bases. Triangularity gives a Riesz basis
for every subunion containing the root, together with
recursive reconstruction. This triangular conclusion also
follows by iterating the earlier two-set theorem, as
explained in Remark~\ref{rem:iteration-Lee}.

For equal satellite domains,
Proposition~\ref{prop:equal-satellites} gives an exact
principal-minor criterion for rooted subunions. When the
root domain also coincides with the satellites,
Proposition~\ref{prop:common-domain} treats all subunions
and supplies singular-value Riesz bounds. Generic shifts
and the explicit prime construction give full hierarchies.
Example~\ref{ex:root-condition-essential} shows that the
triangular condition alone does not do so. The rooted
operator argument also extends to full-rank lattices in
higher dimensions without product assumptions.

For unequal satellites, a direction for further work is to
find usable conditions beyond triangularity. The sampling
blocks act on different Paley--Wiener spaces, so a scalar
inverse does not directly invert the block operator.
It is also natural to ask which additional hypotheses
give compatibility for subunions omitting the root.


For common domains, Remark~\ref{rem:prime-shifts} gives
explicit shifts for arbitrary prescribed distinct integer
translations, while Corollary~\ref{cor:common-domain-hierarchy}
gives almost-everywhere compatibility. A quantitative
direction is to select shifts that make
\[
\min_{\emptyset\ne J\subset\{1,\ldots,N\}}
       \sigma_{\min}(M_J)
\]
as large as possible, and to obtain useful estimates in
terms of the number and arithmetic configuration of the
translations. It would also be useful to quantify the
trade-off between denominator size, spatial spread, and
conditioning for explicit constructions.

\bmhead{Acknowledgements}

The authors would like to thank Andrei Caragea and G\"{o}tz Pfander for fruitful discussions, which initiated this project in 2021. 
During the final manuscript preparation, a large language model (GPT-6 Astra) was used to refine and verify the proofs, and in particular to generalize the 1-dimensional results to higher dimensions (Section~\ref{sec:higher-dimensional}).

%

\section*{Declarations}

\subsection*{Funding}

D.~G.~Lee was supported by the National Research Foundation of Korea (NRF) grant funded by the Korean government (MSIT) (RS-2026-25598099).


\subsection*{Conflict of interest}

On behalf of all authors, the corresponding author states that there is no conflict of interest.

\subsection*{Availability of data and materials}

Not applicable.

\subsection*{Authors' contributions}
All authors contributed equally to this work.

\end{document}